\documentclass{amsart}
\makeatletter
\@ifundefined{subjclassname@2020}{%
  \@namedef{subjclassname@2020}{\textup{2020} Mathematics Subject Classification}%
}{}
\makeatother
\usepackage{mathtools}
\usepackage{amsmath,amssymb,amsthm,mathrsfs,array}
\usepackage[nocompress]{cite}
\usepackage{verbatim}
\usepackage{url}
\usepackage{xcolor}

\newcommand{\re}{\mathbb{R}}
\newcommand{\mR}{\mathbb{R}}

\newcommand{\N}{\mathbb{N}}

\def\af{\alpha}

\newcommand{\reff}[1]{(\ref{#1})}

\newcommand{\qmod}[1]{\mbox{QM}[#1]}
\newcommand{\ideal}[1]{\mbox{Ideal}[#1]}
\newcommand{\st}{\mathit{s.t.}}

\newcommand{\bdes}{\begin{description}}
	\newcommand{\edes}{\end{description}}
\newcommand{\bal}{\begin{align}}
	\newcommand{\eal}{\end{align}}
\newcommand{\bnum}{\begin{enumerate}}
	\newcommand{\enum}{\end{enumerate}}
\newcommand{\bit}{\begin{itemize}}
	\newcommand{\eit}{\end{itemize}}
\newcommand{\bea}{\begin{eqnarray}}
	\newcommand{\eea}{\end{eqnarray}}
\newcommand{\be}{\begin{equation}}
	\newcommand{\ee}{\end{equation}}
\newcommand{\baray}{\begin{array}}
	\newcommand{\earay}{\end{array}}
\newcommand{\bsry}{\begin{subarray}}
	\newcommand{\esry}{\end{subarray}}
\newcommand{\bca}{\begin{cases}}
	\newcommand{\eca}{\end{cases}}
\newcommand{\bcen}{\begin{center}}
	\newcommand{\ecen}{\end{center}}
\newcommand{\bbm}{\begin{bmatrix}}
	\newcommand{\ebm}{\end{bmatrix}}
\newcommand{\bmx}{\begin{matrix}}
	\newcommand{\emx}{\end{matrix}}
\newcommand{\bpm}{\begin{pmatrix}}
	\newcommand{\epm}{\end{pmatrix}}
\newcommand{\btab}{\begin{tabular}}
	\newcommand{\etab}{\end{tabular}}

\theoremstyle{plain}
\newtheorem{theorem}{Theorem}[section]

\newtheorem{lemma}[theorem]{Lemma}

\newtheorem{corollary}[theorem]{Corollary}

\newtheorem*{claim*}{Claim}
\newtheorem{thm}[theorem]{Theorem}
\theoremstyle{definition}
\newtheorem{example}[theorem]{Example}

\newtheorem{remark}[theorem]{Remark}

\numberwithin{equation}{section}
\numberwithin{table}{section}

\begin{document}
\newcommand{\dist}{\operatorname{dist}}
\newcommand{\mcM}{\mathcal M}
\newcommand{\bbB}{\mathbb B}
\title[Exact relaxation orders of the SOS hierarchy]{Quantitative Bounds on the Exact Relaxation Order of the Sum-of-Squares Hierarchy}

\author[Lei Huang]{Lei Huang}
\address{Lei Huang,Department of Applied Mathematics, The Hong Kong Polytechnic University, Hung Hom, Kowloon, Hong Kong, China.}
\email{happylei.huang@polyu.edu.hk}

\date{}
\begin{abstract}
The sum-of-squares hierarchy is a powerful method for solving polynomial optimization globally. Under the Archimedean assumption, the hierarchy is known to exhibit finite convergence for generic input polynomials. However, it remains unclear in general which quantitative parameters govern the  smallest exact relaxation order and how this order depends on them. In this paper, we establish an explicit upper bound on this order under the Archimedean assumption and the classical optimality conditions at every minimizer. This bound depends explicitly on the input degrees, coefficient norms, quantitative optimality parameters, the Łojasiewicz exponent and constant associated with the constraint polynomials, and an objective separation gap.
\end{abstract}

\maketitle
\enlargethispage{4pt}

\section{Introduction}\label{sec:intro}
Consider the polynomial optimization problem
\be\label{eq:pop}
\left\{\baray{rl}
 \min & f(x)\\
 \st & c_j(x)=0\quad(j\in\mathcal E),\\
     & c_j(x)\ge0\quad(j\in\mathcal I),
\earay\right.
\ee
where $f,c_j$ are real polynomials in $x=(x_1,\ldots,x_n)$,
and $\mathcal E, \mathcal I$ are disjoint index sets of
equality and inequality constraints, respectively.
Denote by $X$ the feasible set of \reff{eq:pop}, by
$f_{\min}$ its optimal value, and by
$X^*$ its set of minimizers.
For an introduction to polynomial optimization and its
applications, we refer to the books and surveys
\cite{bcr,HDLJ,LasBk15,Lau09,MarshallBook,niebook,Sch09,sk09}.

A standard method for solving \reff{eq:pop} globally is the sum-of-squares (SOS) hierarchy proposed in \cite{Lasserre,paparri}, which consists of a sequence of nested
semidefinite programming relaxations. To describe the SOS hierarchy, let $\mathbb{R}[x]$ denote the ring of real polynomials in
$x$. Denote the polynomial tuples $c_{\mathcal E}=(c_j)_{j\in\mathcal E}$ and $c_{\mathcal I}=(c_j)_{j\in\mathcal I}$.  The ideal generated by $c_{\mathcal E}$ is
\[
\ideal{c_{\mathcal E}} = \{ \sum_{j\in \mathcal E} p_j c_j \;|\;
 p_j \in \mathbb{R}[x]\,\, (j\in \mathcal E)\}.
\]
For an integer $k\ge0$, the degree-$k$ truncation of $\ideal{c_{\mathcal E}}$ is
\[
\ideal{c_{\mathcal E}}_k = \{ \sum_{j\in \mathcal E} p_j c_j \;|\;
 p_j \in \mathbb{R}[x],\ \deg(p_j c_j) \le k
 \,\, (j\in \mathcal E)\}.
\]
A polynomial $p$ is said to be an SOS if
$p=p_1^2+\dots+p_t^2$ for some  $p_1,\dots,p_t \in \mathbb{R}[x]$.
The set of all SOS polynomials in $x$ is denoted by $\Sigma[x]$. Write $\Sigma[x]_k$ for the set of SOS polynomials of
degree at most $k$.
The  quadratic module generated by  $c_{\mathcal I}$ is
\[
\qmod{c_{\mathcal I}} = \{ \sigma_0+\sum_{j\in \mathcal I} \sigma_j c_j \;|\;
  \sigma_0,\, \sigma_j \in \Sigma[x]\,\, (j\in \mathcal I)\},
\]
and its degree-$k$ truncation  is
\[
\qmod{c_{\mathcal I}}_{k}
=\{\sigma_0+\sum_{j\in\mathcal I}\sigma_jc_j :
\sigma_0\in\Sigma[x]_k,\;
\sigma_j\in\Sigma[x]_{k-\deg(c_j)}\ (j\in\mathcal I)\}.
\]
The $k$th order SOS relaxation for solving \reff{eq:pop} is
\be\label{eq:sos}
 \left\{ \baray{rl}
	\sup & \gamma \\
	\st & f- \gamma \in
	\ideal{c_{\mathcal{E}}}_{2k} +\qmod{c_{\mathcal{I}}}_{2k}.
	\earay \right.
\ee
Let $f_k$ denote the optimal value of \reff{eq:sos}. Since the truncated ideals and quadratic modules are nested and every polynomial in
$\ideal{c_{\mathcal E}}_{2k}+\qmod{c_{\mathcal I}}_{2k}$
is nonnegative on $X$,  we have  $f_k\le f_{k+1}\le \cdots \le f_{\min}$.
The set $ \ideal{c_{\mathcal E}}+\qmod{c_{\mathcal I}}$ is said to be Archimedean if $N-\|x\|^2\in \ideal{c_{\mathcal E}}+\qmod{c_{\mathcal I}}$ for some $N>0$. Under this assumption, it was shown in  \cite{Lasserre,Putinar} that  $f_k\to f_{\min}$. 
We refer to the recent work \cite{Optimal} for sharp worst-case bounds on the relaxation error
$f_{\min}-f_k$.

The hierarchy \reff{eq:sos} is said to have finite convergence if $f_k=f_{\min}$ for some relaxation order $k$, and  such an order is called an exact relaxation
order. We denote by $k_{\rm cert}$ the smallest exact relaxation
order whenever finite convergence occurs.
In practice, the hierarchy \reff{eq:sos} often exhibits
finite convergence \cite{HL}, and various sufficient conditions
have been established in the literature.
Scheiderer \cite{Slocal} established a local--global principle
for representations of nonnegative polynomials with finitely many zeros.  Marshall \cite{Marshall} proved such representations under
the boundary Hessian condition. Nie \cite{Nie} showed that, under the Archimedean assumption, the SOS hierarchy has finite convergence if the linear independence constraint qualification, strict complementarity and the second order sufficient condition hold at every minimizer.\footnote{Throughout the paper, a minimizer means a global minimizer unless otherwise specified.}  Moreover, these optimality conditions hold for generic
input polynomials, so finite convergence holds generically
under the Archimedean assumption. For convex polynomial optimization, finite convergence has been established under additional curvature or SOS-convexity assumptions and suitable regularity
conditions \cite{dKLconv,Lconv}.  When the equality constraints give a finite set, the SOS hierarchy has finite convergence \cite{LLR,LauFinite,NieVarieties}. 
Further studies on finite convergence include  polynomial
optimization on spheres and products of spheres
\cite{HMSpheres,HuangSphere}, polynomial optimization
with nonreal radical equality ideals \cite{HNY},
and polynomial matrix optimization \cite{HNmatrix}.

While the results above provide sufficient conditions for
finite convergence, a natural quantitative question is
which parameters govern the smallest exact relaxation
order $k_{\rm cert}$ and how it depends on them.
For several classes of problems with finite feasible sets,
explicit upper bounds on $k_{\rm cert}$ are known.
Lasserre \cite{Lgrid} established degree bounds for
polynomial optimization on finite grids, which were
later improved by Laurent \cite{LauFinite}.
For binary polynomial optimization,
Fawzi, Saunderson and Parrilo \cite{FSP} proved that
the  order $\lceil n/2\rceil$ suffices for
homogeneous quadratic objectives. When the objective is an arbitrary polynomial of
degree $d$, Sakaue et al.\ \cite{STKI} established
the upper bound $\lceil(n+d-1)/2\rceil$, which improves
to $\lceil(n+d-2)/2\rceil$ when every monomial has
even degree.
Hua and Qu \cite{HQ} established an effective upper
bound under suitable
finiteness and nonsingularity conditions.
For finite varieties, Baldi, Krick, and Mourrain
\cite{BKM} established explicit degree bounds in terms
of the regularity of the quotient algebra under
suitable assumptions.
For more general feasible sets, Kriel and Schweighofer
\cite[Theorem~37]{KS} established a uniform bound  for fixed constraint
polynomials generating an Archimedean quadratic module,
provided that the objective polynomials have uniformly
bounded degrees and coefficients, and a fixed number
of minimizers satisfying uniform interiority,
separation, and growth conditions.

\subsection*{Contributions}
Despite extensive research on finite convergence  of the SOS hierarchy, little is known about  how to bound the smallest exact relaxation order $k_{\rm cert}$  explicitly for general polynomial optimization \reff{eq:pop}. In this paper,   we establish explicit upper bounds on $k_{\rm cert}$  under the Archimedean assumption and the classical
optimality conditions at every minimizer.
Our results are not restricted to problems with finite
feasible sets or interior minimizers.

A key issue in establishing such bounds is to identify
a set of quantitative parameters sufficient to control
$k_{\rm cert}$.
As shown in \cite{Nie}, finite convergence is closely
related to the optimality conditions at the minimizers.
However, the quantitative parameters associated with
these local optimality conditions alone are insufficient
to bound $k_{\rm cert}$.
Indeed, Henrion, Le Franc and Magron \cite{HLM}
exhibited a family of univariate polynomial optimization
problems for which the local optimality parameters
remain fixed, while the smallest exact relaxation
order tends to infinity.
In this example, one can verify that the \L ojasiewicz constant associated
with the constraint polynomials becomes unbounded.
This illustrates the importance of incorporating global
quantitative properties into the bounds.

In addition to the quantitative optimality parameters,
degrees and coefficient norms of the input polynomials,
our bounds involve two types of global quantitative
parameters: the \L ojasiewicz exponent and constant
associated with the constraint polynomials, and an
objective separation gap, which measures how much the
objective exceeds $f_{\min}$ away from the
minimizers.
The quantitative parameters used in our bounds are
\begin{equation}\label{eq:inputs}
 n,\ |\mathcal E|,\ |\mathcal I|,\ d,\ C,\
 \alpha,\beta,\theta,\
 s,\ \eta_{X^*},\ E,\ \kappa,\ \Delta_\rho.
\end{equation}
We describe these parameters as follows.

\begin{description}
\item[$n$] The number of variables in \reff{eq:pop}.

\item[$|\mathcal E|,|\mathcal I|$]
The numbers of equality and inequality constraints in
\reff{eq:pop}, respectively.

\item[$d$] The maximum degree of $f$ and  $c_j$ $(j\in \mathcal E \cup \mathcal I)$.

\item[$C$] A bound on the coefficient $1$-norms of
$f-f_{\min}$ and  $c_j$ $(j\in \mathcal E \cup \mathcal I)$, i.e.,
$
C\ge\max \{1,\,\|f-f_{\min}\|_1,\,
\|c_j\|_1~~(j\in\mathcal E\cup\mathcal I)\}.
$

\item[$\alpha,\beta,\theta$]
The quantitative parameters associated with the optimality
conditions, as defined in \reff{def:alphabeta}.

\item[$s,\eta_{X^*}$] The number of minimizers
and their minimum pairwise distance. Write $X^*=\{x^{(1)},\ldots,x^{(s)}\}$.
For $s\ge2$, define
$\eta_{X^*}=\min_{i<j}\|x^{(i)}-x^{(j)}\|$.
For $s=1$, set $\eta_{X^*}=1$.

\item[$E,\kappa$]
The \L ojasiewicz exponent and constant, respectively,
in \reff{eq:error}.

\item[$\Delta_{\rho}$]
The objective separation gap at radius
$\rho>0$, defined by 
\[
\Delta_\rho=\min\{f(x)-f_{\min}:x\in X,\
\dist(x,X^*)\ge\rho\}.
\]
If there is no $x\in X$ with $\dist(x,X^*)\ge\rho$,
set $\Delta_\rho=1$.
\end{description}

For convenience, we assume that
$X\subseteq\{x\in\mR^n:\|x\|\le1\}$  throughout the paper.
Under the Archimedean assumption, a suitable rescaling
of the variables ensures that
$1-\|x\|^2\in\ideal{c_{\mathcal E}}+\qmod{c_{\mathcal I}}$.
Our main result, stated below, provides an explicit upper
bound on $k_{\rm cert}$
in terms of the quantitative parameters in \reff{eq:inputs}.

\begin{thm}\label{th:struct}
Suppose that $1-\|x\|^2\in\ideal{c_{\mathcal E}}+\qmod{c_{\mathcal I}}$.
If the linear independence constraint qualification,
strict complementarity, and the second order sufficient condition
hold at every minimizer of \reff{eq:pop}, then the smallest exact relaxation order satisfies
\begin{equation}\label{eq:main-order-bound}
 k_{\rm cert}
 \le4C_0(2|\mathcal E|+|\mathcal I|)^3n^2d^6\kappa^7
 \left(\frac{1+\Delta_{\widetilde\rho}^{-1}}
 {\widetilde\rho}\right)^{
 1310Es\widetilde\rho^{-2}\ln(1/\widetilde\rho)},
\end{equation}
where $C_0$ is the constant in \reff{eq:kB} and
\begin{equation}\label{eq:tilde-radius-definition}
 \widetilde\rho=\frac{1}{Ks^7}
 \left(\frac{\alpha\beta\theta}{C}\right)^{12}
 \left(\frac{\eta_{X^*}}{2s^2\sqrt{2n}}\right)^{4s-2},
\end{equation}
with $K$ explicitly given in \reff{eq:main-radius-bound}
depending only on $n,d,|\mathcal E|$, and $|\mathcal I|$.
\end{thm}

\vspace{.3cm}

We remark that the constant $C_0$ may depend on an
integer $k_0\ge1$ satisfying
$1-\|x\|^2\in\ideal{c_{\mathcal E}}_{2k_0}
+\qmod{c_{\mathcal I}}_{2k_0}$, but is independent of
all other quantitative parameters
(see Section~\ref{MatrixPos}).

In Appendix~\ref{sec:uniform}, we derive an upper bound
on $s$ and a lower bound on $\eta_{X^*}$ in terms of
the other quantitative parameters.
These bounds allow us to eliminate the explicit dependence
on $s$ and $\eta_{X^*}$ from the relaxation order bound
in Theorem~\ref{th:struct}, as shown in the following
corollary.

\begin{corollary}\label{cor:uniform-order}
Under the assumptions of Theorem~\ref{th:struct}, the smallest exact relaxation order satisfies
\begin{equation}\label{eq:uniform-order-bound}
 k_{\rm cert}
 \le4C_0(2|\mathcal E|+|\mathcal I|)^3
 n^2d^6\kappa^7\left(\frac{1+\Delta_{\rho_*}^{-1}}{\rho_*}\right)^{
 1310E\,2^{|\mathcal I|}d^{2n}
 \rho_*^{-2}\ln(1/\rho_*)},
\end{equation}
where the radius $\rho_*$ is
\begin{equation}\label{eq:uniform-radius-definition}
 \rho_*^{-1}
 =K(2^{|\mathcal I|}d^{2n})^7
 \left(2(2^{|\mathcal I|}d^{2n})^2
 \sqrt{2n}K_2\right)^{4\cdot2^{|\mathcal I|}d^{2n}-2}
 \left(\frac{C}{\alpha\beta\theta}\right)^{
 48\cdot2^{|\mathcal I|}d^{2n}-12}.
\end{equation}
Here, $C_0$ and $K$ are as in Theorem~\ref{th:struct}.
The constant $K_2$, given explicitly in
\reff{eq:K2-definition}, depends only on
$n,d,|\mathcal E|$, and $|\mathcal I|$.
\end{corollary}

\subsection*{Proof sketch} 
The key idea is to construct a positive definite matrix
representation of a suitable residual polynomial, with
explicit control of its degree and coefficient norm.
The proof of Theorem~\ref{th:struct} consists of four
main steps. For the constructions in Steps~1 and~2,
we assume that the first coordinates of the minimizers
are pairwise distinct. This assumption is removed in
Step~3.

\medskip
\noindent
\textbf{Step 1.} 
In Section~\ref{sec:proof}, we construct a
 residual polynomial 
\[
r=f-f_{\min}-\omega^2\sum_{j\in\mathcal I}q_j^2c_j-\sum_{j\in\mathcal E}\psi_j c_j, 
\]
where $q_j$ and $\psi_j$ are obtained by combining local
corrections based on the Karush--Kuhn--Tucker (KKT) multipliers via Hermite
interpolation, and $\omega$ is a polynomial localization
factor constructed using the objective separation gap
$\Delta_\rho$.
We show that $r(x^{(i)})=0$, $\nabla r(x^{(i)})=0$, and
$\nabla^2r(x^{(i)})\succeq\tfrac{\theta}{2}I_n$
at every minimizer $x^{(i)}\in X^*$.
Moreover, for a suitably chosen radius $\rho>0$,
$r$ satisfies the global quadratic growth bound
\[
r(x)\ge\tfrac18\min\{\theta,\Delta_\rho\}
\dist(x,X^*)^2,\quad \forall\,x\in X.
\]

\medskip
\noindent
\textbf{Step 2.}
In Section~\ref{sec:divide}, we construct a polynomial
vector $v$ whose zero set is exactly $X^*$ and whose norm
is comparable to $\dist(x,X^*)$ on the unit ball.
Using polynomial division and the properties of $r$
established in Step~1, we obtain a symmetric polynomial matrix $H$ satisfying
$r=v^{\rm T}Hv$, $H(x)\succeq\mu I_n$ for all $x\in X$, with
\[
\mu=\frac{\min\{\theta,\Delta_\rho\}}
{16s^2|v|_1^2}>0.
\]
We also derive explicit upper bounds on $\deg(H)$
and $|H|_1$.

\medskip
\noindent
\textbf{Step 3.}
In Section~\ref{sec:quantitative}, we  choose an orthogonal transformation $y=Ux$
such that the first coordinates of the transformed
minimizers are pairwise distinct, with a quantitative
lower bound on their separation.
Applying the constructions in Steps~1 and~2 to the transformed problem, we obtain the corresponding polynomial vector $\widetilde v$, polynomial matrix $\widetilde H$, and a constant $\widetilde\mu>0$ such that $\widetilde H(y)\succeq\widetilde\mu I$
for all $y\in UX$. We derive explicit bounds on $\deg\widetilde H$ and
$|\widetilde H|_1/\widetilde\mu$ in terms of the quantitative parameters in \reff{eq:inputs}.

\medskip
\noindent
\textbf{Step 4.}
In Section~\ref{sec:main-proof}, we return to the original
variables by substituting $y=Ux$. The constructions
in Steps~1--3 yield
\[
f-f_{\min}
=\widetilde v(Ux)^{\rm T}
\widetilde H(Ux)\widetilde v(Ux)+\sum_{j\in\mathcal I}
\widetilde\omega(Ux)^2
\widetilde q_j(Ux)^2c_j(x)+\sum_{j\in\mathcal E}
\widetilde\psi_j(Ux)c_j(x),
\]
where $\widetilde H(Ux)\succeq\widetilde\mu I_n$
for all $x\in X$. Combining the estimates in Step~3 with a Bernstein norm estimate under orthogonal transformations, we apply the
quantitative matrix Positivstellensatz in
Theorem~\ref{th:matrix-degree}  to obtain an SOS certificate for $f-f_{\min}$ with an explicit degree bound. This yields the upper bound on $k_{\rm cert}$ in Theorem~\ref{th:struct}. Using the bounds on the number and separation of minimizers established in Appendix~\ref{sec:uniform},
we also obtain Corollary~\ref{cor:uniform-order}.

\medskip

The paper is organized as follows.
Section~\ref{sec:setting} reviews some basic results
in nonlinear optimization and real algebraic geometry.
Sections~\ref{sec:proof}--\ref{sec:order-bounds} establish
Theorem~\ref{th:struct} and Corollary~\ref{cor:uniform-order},
as outlined above.
Appendix~\ref{app:polynomial-estimates} provides auxiliary
polynomial estimates, while Appendix~\ref{sec:uniform}
gives bounds on the number and separation of minimizers.

\section{Preliminaries}\label{sec:setting}

\subsection*{Notation}

The symbol $\mathbb{N}$ (resp., $\mathbb{R}$)
denotes the set of nonnegative integers (resp., real numbers).
For $x = (x_1,\dots,x_n)\in\mathbb R^n$,
$\alpha = (\af_1, \ldots, \af_n)\in\mathbb N^n$ and $t\in\mathbb N$, denote
\[
x^{\alpha} := x_1^{\alpha_{1}}\cdots x_n^{\alpha_{n}}, \quad
|\alpha| :=  \alpha_{1}+\cdots+\alpha_{n},\quad \mathbb N_t^n:=\{\alpha\in\mathbb N^n:|\alpha|\le t\}.
\]
For a vector $v$, $\|v\|$ denotes its Euclidean norm.
For a matrix $A$, denote by $A^{\rm T}$, $\|A\|_2$ and
$\|A\|_F$ its transpose, spectral norm and
Frobenius norm, respectively.
For a symmetric matrix $A$, we write $A\succeq0$ if
$A$ is positive semidefinite.
For a set $S\subseteq\mR^n$, let $|S|$ denote its cardinality
and $\dist(x,S):=\inf_{z\in S}\|x-z\|$ the distance
from $x$ to $S$.
Denote the unit ball in $\mR^n$ by
$\bbB^n:=\{x\in\mR^n:\|x\|\le1\}$.

For $t\in\mathbb N$, let $\mathbb R[x]_t$ denote the
space of polynomials of total degree at most $t$.
For a polynomial
$p=\sum_{\alpha\in\mathbb N_t^n}p_\alpha x^\alpha$,
let $\deg(p)$ denote its total degree and define
its coefficient norm  by
$\|p\|_1:=\sum_{\alpha\in\mathbb N_t^n}|p_\alpha|$.
For a polynomial matrix $P=(p_{ij})$, define
$
\deg(P):=\max_{i,j}\deg(p_{ij})$, $
|P|_1:=\sum_{i,j}\|p_{ij}\|_1$.
The same definitions apply to polynomial vectors.
For a twice differentiable function $f$,  write $\partial_i f$ and
$\partial_{jk}f$ for its first and second order partial
derivatives, and $\nabla f$ and $\nabla^2 f$ for its
gradient and Hessian, respectively.

\subsection{Optimality conditions}

We  review some  classical optimality conditions in nonlinear programming \cite{Bertsekas,SunYuan}.
Let $x\in\mR^n$ be a feasible point of \reff{eq:pop}. 
Denote by
\[
J(x):=\{j\in\mathcal E\cup\mathcal I:c_j(x)=0\},
\qquad I_x:=J(x)\cap\mathcal I
\]
the index sets of active constraints and active inequality
constraints at $x$, respectively. Write $c_{J(x)}:=(c_j)_{j\in J(x)}$ and define
\[
\nabla c_{J(x)}(x):=[\nabla c_j(x)]_{j\in J(x)},\quad
T_x:=\{v\in\mR^n:\nabla c_{J(x)}(x)^{\rm T}v=0\},
\]
where $\nabla c_{J(x)}(x)$ is the matrix whose columns
are the gradients $\nabla c_j(x)$ $(j\in J(x))$.
 The linear independence constraint qualification (LICQ)
is said to hold at $x$ if these gradients are linearly
independent.

Suppose $x^*$ is a local minimizer of \reff{eq:pop}.   If the LICQ holds at $x^*$,
there exists a unique vector
of Lagrange multipliers
$\lambda=(\lambda_j)_{j\in\mathcal E\cup\mathcal I}$
such that
\be\label{kkteq}
\nabla f(x^*)=\sum_{j\in\mathcal E\cup\mathcal I}
\lambda_j\nabla c_j(x^*),\qquad
\lambda_j\ge0,\quad
\lambda_jc_j(x^*)=0\quad(j\in\mathcal I).
\ee
If $\lambda_j(x^*)>0$ for all $j\in I_{x^*}$,
strict complementarity (SC) is said
to hold at $x^*$. Define the Lagrangian function
associated with $x^*$ by
\[
 \mathscr{L}_{x^*}(x)=f(x)-\sum_{j\in\mathcal E\cup\mathcal I}\lambda_j c_j(x).
\]
Under the LICQ, the second order necessary condition must
hold at $x^*$, i.e.,
\[
h^{\rm T}\nabla^2 \mathscr{L}_{x^*}(x^*) h \ge 0
\qquad \text{for every } h\in T_{x^*}.
\]
The second order sufficient condition (SOSC) is said to hold at $x^*$ if
\[
h^{\rm T}\nabla^2 \mathscr{L}_{x^*}(x^*) h > 0
\qquad \text{for every } 0\neq h\in T_{x^*}.
\]
If the LICQ, SC and  SOSC hold at $x^*$, then $x^*$ is a strict local minimizer of \reff{eq:pop}.

\subsection{Matrix Positivstellensatz}
\label{MatrixPos}
A polynomial matrix $P\in\mathbb R[x]^{m \times m}$
is said to be an SOS matrix if
$P=\sum_{i=1}^t P_i^{\rm T}P_i$ for some polynomial matrices
$P_i\in\mathbb R[x]^{m \times m}$.
Suppose that $\ideal{c_{\mathcal E}}+\qmod{c_{\mathcal I}}$
is Archimedean. The matrix Putinar Positivstellensatz \cite{SchererHol}
states that every symmetric polynomial matrix
$F\in\mathbb R[x]^{m\times m}$ that is positive definite
on $X$ admits a representation
\begin{equation}\label{eq:matrix-putinar}
	F=S_0+\sum_{j\in\mathcal I}c_jS_j
	+\sum_{j\in\mathcal E}c_jS_j,
\end{equation}
where $S_0$ and $S_j$ $(j\in\mathcal I)$ are SOS matrices,
and $S_j$ $(j\in\mathcal E)$ are symmetric polynomial matrices.

To state a quantitative version of the matrix Putinar
Positivstellensatz \cite[Theorem~3.3]{Huang}, we introduce the Bernstein norm.
Let
\begin{equation}\label{eq:simplex}
 \mathcal D=\left\{x\in\mathbb R^n:
 x_i\ge-1~(i=1,\ldots,n),\ 
 \sum_{i=1}^n x_i\le\sqrt n\right\}.
\end{equation}
Clearly, $\bbB^n\subseteq\mathcal D$.
For $t\in\mathbb N$,
the Bernstein basis of degree $t$ on $\mathcal D$
consists of the polynomials
\[
 B_\alpha^{(t)}(x)
 =\frac{t!}{(t-|\alpha|)!\prod_{i=1}^n\alpha_i!(n+\sqrt n)^t}
 \Bigl(\sqrt n-\sum_{i=1}^n x_i\Bigr)^{t-|\alpha|}
 \prod_{i=1}^n(1+x_i)^{\alpha_i}
 \quad (\alpha\in\mathbb N_t^n).
\]
 Every symmetric polynomial matrix $F$ with $\deg F\le t$
has a unique representation
$F(x)=\sum_{\alpha\in\mathbb N_t^n}
 F_\alpha^{(t)}B_\alpha^{(t)}(x)$,
where $F_\alpha^{(t)}$ are symmetric matrices.
The Bernstein norm of $F$ with respect to this basis
is defined by $\|F\|_{\mathrm B,t}:=
 \max_{\alpha\in\mathbb N_t^n}\|F_\alpha^{(t)}\|_2$.
For convenience, write
$\|F\|_{\mathrm B}:=\|F\|_{\mathrm B,\deg F}$.
Since the Bernstein basis polynomials are nonnegative
and sum to one on $\mathcal D$, we have
$\max_{x\in\mathcal D}\|F(x)\|_2
 \le\|F\|_{\mathrm B,t}$.

By the classical semialgebraic \L ojasiewicz inequality
\cite{bcr,Loj1959}, there exist $E,\kappa\ge1$ such that
\begin{equation}\label{eq:error}
 \dist(x,X)^E\le\kappa\max\left\{
 0,\,
 \frac{-c_j(x)}{\|c_j\|_{\mathrm B}}~(j\in\mathcal I),\,
 \frac{|c_j(x)|}{\|c_j\|_{\mathrm B}}~(j\in\mathcal E)
 \right\},
 \quad \forall\,x\in\mathcal D.
\end{equation}
The following result is adapted from~\cite[Theorem~3.3]{Huang} to accommodate equality constraints.
We also refer to \cite{TranToh} for related degree bounds.

\begin{theorem}
\label{th:matrix-degree}
Suppose that $F\in\mathbb R[x]^{m\times m}$ is symmetric
and $1-\|x\|^2\in
\ideal{c_{\mathcal E}}+\qmod{c_{\mathcal I}}$.
If $F(x)\succeq F_{\min}I_m\succ0$ on $X$, then $F$
admits a representation of the form
\reff{eq:matrix-putinar} with
$\deg S_0\le2k$ and
$\deg(c_jS_j)\le2k$ $(j\in\mathcal E\cup\mathcal I)$
whenever
\begin{equation}\label{eq:kB}
k\ge 
C_0\,8^{7E}(2|\mathcal E|+|\mathcal I|)^3n^2d^6
\kappa^7(\deg F)^{14E} \left(\frac{\|F\|_{\mathrm B}}{F_{\min}}\right)^{7E+3},
\end{equation}
where $C_0\ge1$ is a constant whose dependence on the
constraint polynomials is specified below, and $E,\kappa$ denote the
exponent and constant in the
\L ojasiewicz inequality \reff{eq:error}, respectively. 
\end{theorem}

Suppose that
$1-\|x\|^2\in
\ideal{c_{\mathcal E}}_{2k_0}
+\qmod{c_{\mathcal I}}_{2k_0}$
for some integer $k_0\ge1$.
The constant $C_0$ in Theorem~\ref{th:matrix-degree}
may depend on $k_0$ but is independent of all other
parameters.
In the degree bound given in \cite[Theorem~3.3]{Huang},
the dependence on $k_0$ is absorbed into the
constant $C_0$ for simplicity.
Since we assume $X\subseteq\mathbb B^n$, one can always
add the redundant constraint $1-\|x\|^2\ge0$,
in which case $k_0=1$ and $C_0$ can be taken as
an absolute constant.
Since our main interest is the dependence of the smallest exact
relaxation order on the quantitative optimality and
geometric parameters, we adopt the same convention
as in \cite[Theorem~3.3]{Huang}.

\section{A residual polynomial with global quadratic growth}
\label{sec:proof}

This section carries out Step~1 of the proof sketch.
We first construct a local residual polynomial $r_0$
whose value and gradient vanish and whose Hessian is
positive definite at a fixed minimizer, yielding a local quadratic growth bound.
We then combine the local corrections through Hermite interpolation to obtain a single residual polynomial $r_1$
satisfying the same local properties at every minimizer. Since these local properties do not guarantee nonnegativity
of $r_1$ on the entire feasible set $X$, we introduce a
polynomial localization factor to construct a residual
polynomial $r$ that satisfies a global quadratic growth
bound on $X$. Throughout this section, we work under the assumptions
of Theorem~\ref{th:struct}.

\subsection{A local residual polynomial}\label{sec:local}

Let $x^*$ be a minimizer of \reff{eq:pop}.
Since the LICQ, SC, and SOSC hold at $x^*$,
 there exist $0<\alpha,\beta,\theta\le1$ such that
\be\label{eq:margins}
\begin{aligned}
 \nabla c_{J(x^*)}(x^*)^{\rm T}\nabla c_{J(x^*)}(x^*)&\succeq\alpha^2 I_{|J(x^{*})|},
 \quad\lambda_j\ge\beta~~(j\in I_{x^*}),\\
 h^{\rm T}\nabla^2\mathscr{L}_{x^*}(x^*)h&\ge\theta\|h\|^2\quad (\forall\, h\in T_{x^*}),
\end{aligned}
\ee
where $\lambda_j$ are the Lagrange multipliers  in \reff{kkteq}.
We set $\alpha=1$ if $J(x^*)=\varnothing$,
$\beta=1$ if $I_{x^*}=\varnothing$, and
$\theta=1$ if $T_{x^*}=0$.  Choose $M\ge\|\nabla^2\mathscr{L}_{x^*}(x^*)\|_2$ and put
\be\label{eq:t}
 \tau=\frac{M+2M^2/\theta+\theta}{4\beta\alpha^2}.
\ee
 Define the local residual polynomial 
\be\label{eq:r0}
 r_0=f-f_{\min}-\sum_{j\in\mathcal I}\lambda_j(1-\tau c_j)^2c_j-\sum_{j\in\mathcal E}(\lambda_j-2\tau c_j) c_j.
\ee
Let $D_0\ge \deg r_0$ be an integer and choose $\rho>0$ such that
\be\label{eq:rho}
 \rho D_0(D_0-1)(D_0-2)\|r_0\|_1\le\tfrac{\theta}{4}.
\ee
The following lemma shows that the correction in \reff{eq:r0}
extends the positive curvature of the Lagrangian  on the tangent space to all
ambient directions and yields a local quadratic growth bound.

\begin{lemma}\label{lem:hess}
Let $r_0$ be defined by \reff{eq:r0} and let $\rho>0$
satisfy \reff{eq:rho}. Then the following hold:
	\bit
	\item[(i)] $r_0(x^*)=0$, $\nabla r_0(x^*)=0$, and
	$\nabla^2r_0(x^*)\succeq\tfrac{\theta}{2}I_n$.
	\item[(ii)]
	For every $x\in\bbB^n$ with $\|x-x^*\|\le\rho$, we have
	$\nabla^2r_0(x)\succeq\tfrac{\theta}{4}I_n$ and
	\be\label{eq:loc}
	r_0(x)\ge\tfrac{\theta}{8}\|x-x^*\|^2.
	\ee
	\eit
\end{lemma}

\begin{proof}
(i)  Since $c_j(x^*)=0$ for all $j\in J(x^*)$, $\lambda_j=0$ for $j\in\mathcal I\setminus I_{x^*}$, and
$f(x^*)=f_{\min}$, we have $r_0(x^*)=0$.
For each $j\in J(x^*)$, the product rule gives
\[
\begin{aligned}
	\nabla(c_j^2)(x^*)&=0,\qquad
	\nabla(c_j^3)(x^*)=0,\\
	\nabla^2(c_j^2)(x^*)&=2\nabla c_j(x^*)\nabla c_j(x^*)^{\rm T},
	\qquad \nabla^2(c_j^3)(x^*)=0.
\end{aligned}
\]
 Expanding the terms in \reff{eq:r0}, we obtain
\[
r_0=\mathscr L_{x^*}-f_{\min}
+\sum_{j\in\mathcal I}\lambda_j(2\tau c_j^2-\tau^2c_j^3)
+2\tau\sum_{j\in\mathcal E}c_j^2.
\]
Since $\lambda_j=0$ for $j\in\mathcal I\setminus I_{x^*}$,
it follows from the KKT conditions \reff{kkteq} and the
above derivative identities that $\nabla r_0(x^*)=\nabla \mathscr{L}_{x^*}(x^*)=0$. The Hessian of $r_0$ at $x^*$ is given by
{\small 
\begin{equation}\label{eq:hess}
 \nabla^2r_0(x^*)=\nabla^2\mathscr{L}_{x^*}(x^*)
 +4\tau\sum_{j\in \mathcal I}\lambda_j\nabla c_j(x^*)\nabla c_j(x^*)^{\rm T}+4\tau\sum_{j\in\mathcal E}\nabla c_j(x^*)\nabla c_j(x^*)^{\rm T}.
\end{equation}
}
For any $h\in \mR^n$, decompose $h=u+w$ orthogonally, with $u\in T_{x^*}$ and $w\in T_{x^*}^\perp$. Then, $\|h\|^2=\|u\|^2+\|w\|^2$ and $u^{\rm T}\nabla c_j(x^*)=0$ for all $j\in J(x^*)$. By \reff{eq:hess}, we have
\begin{align*}
 h^{\rm T}\nabla^2r_0(x^*)h
 &=(u+w)^{\rm T}\nabla^2\mathscr{L}_{x^*}(x^*)(u+w)+4\tau\sum_{j\in I_{x^*}}\lambda_j
       \big((u+w)^{\rm T}\nabla c_j(x^*)\big)^2\\
 &\quad+4\tau\sum_{j\in\mathcal E}
       \big((u+w)^{\rm T}\nabla c_j(x^*)\big)^2\\
 &=u^{\rm T}\nabla^2\mathscr{L}_{x^*}(x^*)u
   +2u^{\rm T}\nabla^2\mathscr{L}_{x^*}(x^*)w
   +w^{\rm T}\nabla^2\mathscr{L}_{x^*}(x^*)w\\
 &\quad+4\tau\sum_{j\in I_{x^*}}\lambda_j
       \big(w^{\rm T}\nabla c_j(x^*)\big)^2
       +4\tau\sum_{j\in\mathcal E}
       \big(w^{\rm T}\nabla c_j(x^*)\big)^2.
\end{align*}
 Since $u\in T_{x^*}$, \reff{eq:margins} gives
$u^{\rm T}\nabla^2\mathscr{L}_{x^*}(x^*)u\ge\theta\|u\|^2$.
Since $\|\nabla^2\mathscr L_{x^*}(x^*)\|_2\le M$,
it follows from the Cauchy--Schwarz
inequality that
\[
\big|u^{\rm T}\nabla^2\mathscr L_{x^*}(x^*)w\big|
\le M\|u\|\|w\|,\quad
w^{\rm T}\nabla^2\mathscr L_{x^*}(x^*)w
\ge-M\|w\|^2.
\]
Then, we have
\begin{align*}
h^{\rm T}\nabla^2\mathscr{L}_{x^*}(x^*)h
 &\ge\theta\|u\|^2-2M\|u\|\|w\|-M\|w\|^2\\
&\ge \theta\|u\|^2-\left(\frac{\theta}{2}\|u\|^2+\frac{2M^2}{\theta}\|w\|^2\right)
       -M\|w\|^2\\
  &=\frac{\theta}{2}\|u\|^2
       -\left(M+\frac{2M^2}{\theta}\right)\|w\|^2,     
\end{align*}
where the second inequality follows from Young's inequality. Since $\beta\le1$ and $\lambda_j\ge\beta$ for $j\in I_{x^*}$, we have
\begin{align*}
& 4\tau\sum_{j\in I_{x^*}}\lambda_j
       \big(w^{\rm T}\nabla c_j(x^*)\big)^2
       +4\tau\sum_{j\in\mathcal E}
       \big(w^{\rm T}\nabla c_j(x^*)\big)^2\\  &\qquad \ge4\tau\beta\sum_{j\in J(x^*)}
       \big(w^{\rm T}\nabla c_j(x^*)\big)^2
=4\tau\beta\|\nabla c_{J(x^*)}(x^*)^{\rm T}w\|^2
       \ge4\tau\beta\alpha^2\|w\|^2.
\end{align*}
The last inequality follows from \reff{eq:margins} and
the fact that $w\in T_{x^*}^\perp$, which is the column
space of $\nabla c_{J(x^*)}(x^*)$.  
Combining the estimates  and using \reff{eq:t}, we obtain
\begin{align*}
 h^{\rm T}\nabla^2r_0(x^*)h
 &\ge\frac{\theta}{2}\|u\|^2
       +\left(4\tau\beta\alpha^2-M-\frac{2M^2}{\theta}\right)\|w\|^2\\
 &=\frac{\theta}{2}\|u\|^2+\theta\|w\|^2\ge\frac{\theta}{2}\big(\|u\|^2+\|w\|^2\big)
       =\frac{\theta}{2}\|h\|^2,
\end{align*}
which proves (i). 

(ii)  For $x\in\bbB^n$ with $\|x-x^*\|\le\rho$,
it follows from Lemma~\ref{lem:polynomial-estimates}(iv) and
\reff{eq:rho} that
\begin{align*}
 \|\nabla^2r_0(x)-\nabla^2r_0(x^*)\|_2
 &\le D_0(D_0-1)(D_0-2)\|r_0\|_1\|x-x^*\|\\
 &\le \rho D_0(D_0-1)(D_0-2)\|r_0\|_1
 \le\frac{\theta}{4}.
\end{align*}
Hence, for every $h\in\re^n$, we have
\begin{align*}
 h^{\rm T}\nabla^2r_0(x)h
 &=h^{\rm T}\nabla^2r_0(x^*)h
   +h^{\rm T}\big(\nabla^2r_0(x)-\nabla^2r_0(x^*)\big)h\\
 &\ge\frac{\theta}{2}\|h\|^2
   -\|\nabla^2r_0(x)-\nabla^2r_0(x^*)\|_2\|h\|^2\ge\frac{\theta}{4}\|h\|^2,
\end{align*}
which implies $\nabla^2r_0(x)\succeq\tfrac{\theta}{4}I_n$. For every $\xi\in[0,1]$, the point
$(1-\xi)x^*+\xi x$ lies in $\bbB^n$ and its distance
from $x^*$ is at most $\rho$.
Since $r_0(x^*)=0$ and $\nabla r_0(x^*)=0$,
Taylor's formula with integral remainder gives
\begin{align*}
 r_0(x)
 &=r_0(x^*)+\nabla r_0(x^*)^{\rm T}(x-x^*)\\
 &\quad+\int_0^1(1-\xi)(x-x^*)^{\rm T}
   \nabla^2r_0((1-\xi)x^*+\xi x)(x-x^*)\,d\xi\\
 &\ge\frac{\theta}{4}\|x-x^*\|^2\int_0^1(1-\xi)\,d\xi
 =\frac{\theta}{8}\|x-x^*\|^2.
\end{align*}
\end{proof}

We remark that the parameters $\alpha,\beta,\theta$ and $M$ chosen above depend on the fixed minimizer $x^*$, and $\tau$ is determined by them through \reff{eq:t}.

\subsection{A global residual polynomial}\label{sec:localization}
We now combine the local  corrections through Hermite
interpolation and establish a global quadratic growth
bound by polynomial localization. Under the assumptions of Theorem~\ref{th:struct}, every
minimizer of \reff{eq:pop} is isolated \cite{Bertsekas,SunYuan}. Since $X$ is  compact, $X^*$ is finite.
Write $X^*=\{x^{(1)},\ldots,x^{(s)}\}$.
For convenience, we assume that the first coordinates
of the minimizers are pairwise distinct.
This assumption will be removed in Section~\ref{sec:quantitative}.
Denote $a_i=x_1^{(i)}$ for $i=1,\ldots,s$.

For each $i=1,\dots,s$, choose $0<\alpha_i,\beta_i,\theta_i\le1$ and $M_i>0$ such that
\be\label{local:par}
\begin{gathered}
	\nabla c_{J(x^{(i)})}(x^{(i)})^{\rm T}
	\nabla c_{J(x^{(i)})}(x^{(i)})
	\succeq\alpha_i^2 I_{|J(x^{(i)})|},\quad
	\lambda_j(x^{(i)})\ge\beta_i~~(j\in I_{x^{(i)}}),\\
	h^{\rm T}\nabla^2\mathscr L_{x^{(i)}}(x^{(i)})h
	\ge\theta_i\|h\|^2~~(\forall \, h\in T_{x^{(i)}}),\quad
	\|\nabla^2\mathscr L_{x^{(i)}}(x^{(i)})\|_2\le M_i,
\end{gathered}
\ee
where $\lambda_j(x^{(i)})$ are the Lagrange multipliers
associated with $x^{(i)}$.
We adopt the conventions of Section~\ref{sec:local} for empty active sets and trivial tangent spaces. Define the uniform parameters
\be \label{def:alphabeta}
 \alpha=\min_{1\le i\le s}\alpha_i,\quad 
 \beta=\min_{1\le i\le s}\beta_i,\quad
 \theta=\min_{1\le i\le s}\theta_i,\quad 
 M=\max_{1\le i\le s}M_i,
 \ee
 and the uniform correction parameter
 \be \label{def:t}
 \tau=\frac{M+2M^2/\theta+\theta}{4\beta\alpha^2}.
\ee
To combine the local constructions at different minimizers, we use polynomial interpolation. For the nodes $a_1,\ldots,a_s$, define the Lagrange interpolation polynomials $L_i$ and the corresponding Hermite
interpolation polynomials $E_i$ by
\be\label{eq:Hermite}
 L_i(t):=\prod_{k\ne i}\frac{t-a_k}{a_i-a_k},
 \qquad
 E_i(t):=
 \bigl[1-2L_i'(a_i)(t-a_i)\bigr]L_i(t)^2.
\ee
By construction, we have
\be\label{eq:Hermiteproperties}
 L_i(a_k)=E_i(a_k)=\delta_{ik},
 \qquad E_i'(a_k)=0,
 \quad i,k=1,\ldots,s,
\ee
where $\delta_{ik}$ is the Kronecker delta.
Bounds on the degrees and coefficient norms of these polynomials are given in
Section~\ref{sec:quantitative}. Using the Hermite interpolation polynomials, define
\be\label{eq:weights}
\begin{aligned}
 q_j(x)&=\sum_{i=1}^s  E_i(x_1)\sqrt{\lambda_j(x^{(i)})}(1-\tau c_j(x))~~(j\in\mathcal I),\\
\psi_j(x)&=\sum_{i=1}^s E_i(x_1)(\lambda_j(x^{(i)})-2\tau c_j(x))~~(j\in\mathcal E),
\end{aligned}
\ee
where $\lambda_j(x^{(i)})$ are the Lagrange multipliers associated with $x^{(i)}$. Set
\be\label{eq:r1}
 s_1=\sum_{j\in\mathcal I} c_jq_j^2,\qquad
 r_1=f-f_{\min}-s_1-\sum_{j\in\mathcal E}\psi_j c_j.
\ee
Let $D_1\ge \deg r_1$ be an integer and choose $\rho>0$ such that
\be \label{def:nD}
 \rho D_1(D_1-1)(D_1-2)\|r_1\|_1\le\tfrac{\theta}{4}.
\ee

\begin{lemma}\label{lem:manylocal}
Let $r_1$ be defined by \reff{eq:r1} and let $\rho>0$
satisfy \reff{def:nD}. Then the following hold:
\bit
\item[(i)] $r_1(x^{(i)})=0$, $\nabla r_1(x^{(i)})=0$, and
$\nabla^2r_1(x^{(i)})\succeq\tfrac{\theta}{2}I_n$
for all $i=1,\ldots,s$.
\item[(ii)]
For every $x^*\in X^*$ and $x\in\bbB^n$ with
$\|x-x^*\|\le\rho$, we have
$\nabla^2r_1(x)\succeq\tfrac{\theta}{4}I_n$ and
\be\label{eq:manyloc}
r_1(x)\ge\tfrac{\theta}{8}\|x-x^*\|^2.
\ee
\eit
\end{lemma}

\begin{proof}
(i)
Fix $i\in\{1,\ldots,s\}$, write $x^*=x^{(i)}$, and let
$\lambda_j=\lambda_j(x^*)$. By the interpolation identities
\reff{eq:Hermiteproperties}
and complementary slackness, we have
\[
\begin{aligned}
	q_j(x^*)&=\sqrt{\lambda_j},&
	\nabla q_j(x^*)&=-\tau\sqrt{\lambda_j}\,\nabla c_j(x^*)
	&&(j\in\mathcal I),\\
	\psi_j(x^*)&=\lambda_j,&
	\nabla\psi_j(x^*)&=-2\tau\nabla c_j(x^*)
	&&(j\in\mathcal E).
\end{aligned}
\]
In particular, $q_j(x^*)=0$ and $\nabla q_j(x^*)=0$ for
$j\in\mathcal I\setminus I_{x^*}$. Since $f(x^*)=f_{\min}$
and $c_j(x^*)=0$ for $j\in J(x^*)$, it follows from \reff{eq:r1} that $r_1(x^*)=0$. Note that
\[
\begin{aligned}
 \nabla r_1={}&\nabla f
 -\sum_{j\in\mathcal I}\bigl(q_j^2\nabla c_j+2q_jc_j\nabla q_j\bigr)-\sum_{j\in\mathcal E}\bigl(\psi_j\nabla c_j+c_j\nabla\psi_j\bigr).
\end{aligned}
\]
Substituting $x=x^{*}$ and using the KKT conditions \reff{kkteq} yields
\[
\nabla r_1(x^*)
=\nabla f(x^*)-\sum_{j\in J(x^*)}\lambda_j\nabla c_j(x^*)
=0.
\]
For $j\in \mathcal{I}$, the  Hessian of $c_jq_j^2$ is
{\small 
\[
 \nabla^2(c_jq_j^2)=q_j^2\nabla^2c_j+2q_j(\nabla c_j\nabla q_j^{\rm T}+\nabla q_j\nabla c_j^{\rm T})+2c_j\nabla q_j\nabla q_j^{\rm T}+2c_jq_j\nabla^2q_j.
\]
}
For $j\in I_{x^*}$, we have $c_j(x^*)=0$ and  the above identity gives
\[
\nabla^2(c_jq_j^2)(x^*)
=\lambda_j\nabla^2c_j(x^*)
-4\tau\lambda_j\nabla c_j(x^*)\nabla c_j(x^*)^{\rm T}.
\]
For $j\in\mathcal I\setminus I_{x^*}$, the Hessian of
$c_jq_j^2$ vanishes at $x^*$ because both $q_j$ and $\nabla q_j$ vanish there.
For $j\in\mathcal E$, we similarly
obtain
\[
\nabla^2(c_j\psi_j)(x^*)
=\lambda_j\nabla^2c_j(x^*)
-4\tau\nabla c_j(x^*)\nabla c_j(x^*)^{\rm T}.
\]
Then, we have
{\small 
\begin{align*}
	\nabla^2r_1(x^*)
	=\nabla^2\mathscr L_{x^*}(x^*)+4\tau\sum_{j\in\mathcal I}\lambda_j
	\nabla c_j(x^*)\nabla c_j(x^*)^{\rm T} +4\tau\sum_{j\in\mathcal E}
	\nabla c_j(x^*)\nabla c_j(x^*)^{\rm T}.
\end{align*}
}
This is precisely the Hessian formula \reff{eq:hess}
with $r_1$ in place of $r_0$. With the uniform parameters
chosen in \reff{def:alphabeta} and \reff{def:t},
the same argument as in the proof of
Lemma~\ref{lem:hess}(i) yields
$\nabla^2r_1(x^*)\succeq\tfrac{\theta}{2}I_n$.
Since $i$ is arbitrary, this proves (i).

(ii) By (i) and the choice of $\rho$ in \reff{def:nD},
the same argument as in the proof of Lemma~\ref{lem:hess}(ii)
applies to $r_1$ at every $x^*\in X^*$.

\end{proof}

Although $r_1$ satisfies a local quadratic growth bound at every minimizer, it may be negative at feasible
points away from $X^*$.
To obtain a global quadratic growth bound, we introduce
a polynomial localization factor that attenuates the
inequality correction term $s_1$ away from $X^*$
while preserving the value, gradient, and Hessian
of $r_1$ at every minimizer.
Recall the objective separation gap
\be\label{eq:gapdata}
\Delta_\rho=\min\{f(x)-f_{\min}:x\in X,\
\dist(x,X^*)\ge\rho\}.
\ee
If there is no $x\in X$ with $\dist(x,X^*)\ge\rho$,
we set $\Delta_\rho=1$.
Otherwise, $\Delta_\rho>0$ by compactness of $X$. Define
\be\label{eq:manycut}
\begin{aligned}
 N&=\left\lceil \frac{2}{\rho^2}\ln\max\{1,2s^2\|s_1\|_1/\Delta_\rho\}\right\rceil,\\
 w_i(x)&=\left(1-\frac{\|x-x^{(i)}\|^2}{4}\right)^N\,\,(i=1,\dots,s),\quad
 \omega(x)=1-\prod_{i=1}^s(1-w_i(x)).
\end{aligned}
\ee
For $N=0$, set $w_i=1$ for $i=1,\ldots,s$, so that $\omega=1$.
For $N>0$, each $1-w_i$ has degree $2N$, so their
product has degree $2sN$.
Thus, $\deg\omega=2sN$ in both cases.
Define the residual polynomial
\be\label{eq:r_2}
 r=f-f_{\min}-\omega^2s_1-\sum_{j\in\mathcal E}\psi_j c_j.
\ee
The following lemma establishes a global quadratic growth bound for $r$ on $X$.

\begin{lemma}\label{lem:cut}
Let $\rho>0$ satisfy \reff{def:nD}, and let $\omega$
and $r$ be defined by \reff{eq:manycut} and
\reff{eq:r_2}, respectively. Then the following hold:
\bit
\item[(i)] $0\le\omega\le1$ on $X$, and
$\omega(x^{(i)})=1$, $\nabla\omega(x^{(i)})=0$
for $i=1,\ldots,s$.
Moreover, for every $x\in X$ with $\dist(x,X^*)\ge\rho$,
we have $\|s_1\|_1\omega(x)^2\le\tfrac{\Delta_\rho}{2}$.

\item[(ii)] For $i=1,\ldots,s$, we have
$r(x^{(i)})=0$, $\nabla r(x^{(i)})=0$, and
$\nabla^2r(x^{(i)})=\nabla^2r_1(x^{(i)})
\succeq\tfrac{\theta}{2}I_n$.
Moreover,
\be\label{eq:r2growth}
r(x)\ge\tfrac18\min\{\theta,\Delta_\rho\}\,\dist(x,X^*)^2,\quad \forall\, x\in X.
\ee
\eit
\end{lemma}

\begin{proof}
(i)
For $x\in\bbB^n$,  we have
$0\le1-\|x-x^{(i)}\|^2/4\le1$ for all $i=1,\ldots,s$. Thus $0\le w_i\le1$ and $0\le\omega\le1$. Since $1-w_i$ and its gradient vanish at $x^{(i)}$,
applying the product rule to
$1-\omega=\prod_{t=1}^s(1-w_t)$ gives
$\omega(x^{(i)})=1$, $\nabla\omega(x^{(i)})=0.$
For every $x\in X$ with $\dist(x,X^*)\ge\rho$, we have
$\|x-x^{(i)}\|\ge\rho$ for all $i=1,\ldots,s$.
Using $1-\xi\le e^{-\xi}$ for $\xi\ge 0$, we obtain  
\[
w_i(x)
\le\exp\left(-\frac{N\|x-x^{(i)}\|^2}{4}\right)
\le\exp\left(-\frac{N\rho^2}{4}\right).
\]
Since $0\le w_i(x)\le1$, we have
\[
 \omega(x)=\sum_{i=1}^s w_i(x)\prod_{k=1}^{i-1}(1-w_k(x))\le\sum_{i=1}^sw_i(x)
 \le s\exp\left(-\frac{N\rho^2}{4}\right).
\]
By the choice of $N$ in \reff{eq:manycut},
\[
 \|s_1\|_1\omega(x)^2\le s^2\|s_1\|_1\exp\left(-\frac{N\rho^2}{2}\right)\le \frac{s^2\|s_1\|_1}{\max\{1,2s^2\|s_1\|_1/\Delta_\rho\}}
 \le\frac{\Delta_\rho}{2}.
\]
 These arguments also apply when $N=0$, with $w_i=\omega=1$.

 (ii) Fix $x^*\in X^*$. By \reff{eq:r1} and \reff{eq:r_2},
 we have the polynomial identity $r-r_1=(1-\omega^2)s_1$.
It follows from \reff{eq:r1} and Lemma~\ref{lem:manylocal}(i)
that $s_1(x^*)=0$.
By part (i), both $1-\omega^2$ and its gradient vanish
at $x^*$. Hence, $(r-r_1)(x^*)=0$ and
$\nabla(r-r_1)(x^*)=0$. Moreover,
{\small 
\begin{align*}
 \nabla^2(r-r_1)
 =s_1\nabla^2(1-\omega^2)+(1-\omega^2)\nabla^2s_1+\nabla(1-\omega^2)\nabla s_1^{\rm T}
       +\nabla s_1\nabla(1-\omega^2)^{\rm T}.
\end{align*}
}
Since each summand vanishes at $x^*$,
Lemma~\ref{lem:manylocal}(i) gives
$r(x^*)=0$, $\nabla r(x^*)=0,$
$\nabla^2r(x^*)=\nabla^2r_1(x^*)\succeq\tfrac{\theta}{2}I_n.$

It remains to prove \reff{eq:r2growth}.
Since $s_1\ge0$ and $0\le\omega\le1$ on $X$, we have
\[
 r(x)=r_1(x)+(1-\omega(x)^2)s_1(x)\ge r_1(x).
\]
For $x\in X$ with $\dist(x,X^*)\le\rho$,
choose a nearest minimizer $x^*\in X^*$.
By Lemma~\ref{lem:manylocal}(ii),
\[
 r(x)\ge r_1(x)\ge\frac{\theta}{8}\|x-x^*\|^2
 =\frac{\theta}{8}\dist(x,X^*)^2.
\]
For $x\in X$ with $\dist(x,X^*)\ge\rho$, we have
$f(x)-f_{\min}\ge\Delta_\rho$ and
$0\le s_1(x)\le\|s_1\|_1$.
It follows from part (i) that 
\[
 r(x)=f(x)-f_{\min}-\omega(x)^2s_1(x)\ge \frac{\Delta_\rho}{2}
 \ge \frac{\Delta_\rho}{8}\dist(x,X^*)^2,
\]
where the last inequality follows from
$\dist(x,X^*)\le2$ on $X\subseteq\bbB^n$.
Combining the two estimates yields \reff{eq:r2growth}.
\end{proof}

The local quadratic growth bound in
Lemma~\ref{lem:manylocal} does not guarantee that
$r_1$ is nonnegative on the entire set $X$.
The following example illustrates this issue and
the role of the localization factor $\omega$ in
\reff{eq:manycut}.

\begin{example}\label{ex:localization-purpose}
Consider the problem
\be\label{sec2:ex1}
\left\{\baray{rl}
 \min & x+x^2\\
 \st & x\ge 0,\,\, 1-x\ge 0.
\earay\right.
\ee
The unique minimizer is $x^*=0$, at which only
the constraint $x\ge0$ is active.
The corresponding KKT multipliers are $1$ and $0$.
The active constraint gradient equals $1$, the
tangent space is $0$, and the Lagrangian
Hessian equals $2$.
Thus, we may take $\alpha=\beta=\theta=1$ and $M=2$. Here, $\theta=1$ follows our convention for
a trivial tangent space. 

By \reff{def:t}, we have
\[
\tau=\frac{M+2M^2/\theta+\theta}
{4\beta\alpha^2}=\frac{11}{4}.
\]
Since $s=1$, the Hermite interpolation polynomial
is $E_1=1$. Hence, \reff{eq:weights} gives
\[
q_1=1-\frac{11}{4}x,\qquad q_2=0.
\]
Consequently, \reff{eq:r1} yields
\[
s_1=x\left(1-\frac{11}{4}x\right)^2,\quad r_1=x+x^2-s_1
=\frac{13}{2}x^2-\frac{121}{16}x^3.
\]
Thus, $r_1(0)=r_1'(0)=0$ and $r_1''(0)=13>0$,
but $r_1(1)=-\frac{17}{16}<0.$
This shows that the local positive curvature of
$r_1$ does not guarantee its nonnegativity on $X$.

We next illustrate how the localization factor $\omega$
yields a global quadratic growth bound.
Note that
$r_1(x)\ge\frac{87}{32}x^2$ for $0\le x\le1/2$.
Although $\rho=1/2$ does not satisfy \reff{def:nD},
the local quadratic growth bound used in the proof
of Lemma~\ref{lem:cut} holds for this radius. We have $\Delta_\rho=3/4$ and $\|s_1\|_1=225/16$.
By \reff{eq:manycut}, we have
\[
N=\left\lceil8\ln(75/2)\right\rceil=29,
\qquad
\omega(x)=\left(1-\frac{x^2}{4}\right)^{29}.
\]
The estimates in the proof of Lemma~\ref{lem:cut}
then give
\[
r=x+x^2-\omega^2s_1
\ge\frac{3}{32}x^2
\quad(x\in[0,1]).
\]
Moreover, $r''(0)=r_1''(0)=13$.
Thus, the factor $\omega$ yields a global quadratic
growth bound while preserving the local properties
of $r_1$ at the minimizer.
\end{example}

\section{A  positive definite matrix representation}\label{sec:divide}
This section carries out Step~2 of the proof sketch.
We first construct a polynomial vector $v$ whose
zero set is exactly $X^*$ and whose norm is comparable
to $\dist(x,X^*)$ on $\bbB^n$.
Using polynomial division, we obtain a representation
$r=v^{\rm T}Av$, where $A$ is a symmetric polynomial
matrix that is positive definite at every minimizer.
Exploiting the global quadratic growth bound for $r$,
we then construct a symmetric polynomial matrix $H$
such that $r=v^{\rm T}Hv$.
Lemma~\ref{lem:trans} shows that $H(x)\succeq\mu I_n$
for all $x\in X$, with an explicit $\mu>0$, and gives
upper bounds on $\deg H$ and $|H|_1$.

Recall that $a_i=x_1^{(i)}$ for $i=1,\ldots,s$
and that $a_1,\ldots,a_s$ are pairwise distinct. For $s\ge2$, set
\[
\zeta=\min_{1\le i<k\le s}|a_i-a_k|.
\]
When $s=1$, set $\zeta=1$. Using the Lagrange polynomials $L_i$ in \reff{eq:Hermite}, define
\be\label{eq:coordpoly}
 L(t)=\prod_{i=1}^s(t-a_i),\qquad b_j(t)=\sum_{i=1}^s x_j^{(i)}L_i(t)\quad(2\le j\le n).
\ee
Clearly, $L(a_i)=0$ and $b_j(a_i)=x_j^{(i)}$.
Define the polynomial vector $v$ and the constant $C_v$ by
\be\label{eq:v}
\begin{aligned}
	v(x)&=\big(L(x_1),x_2-b_2(x_1),\ldots,x_n-b_n(x_1)\big)^{\rm T},\\
	C_v&=(2/\zeta)^{s-1}
	\big(1+(\textstyle\sum_{j=2}^n\|b_j'\|_1^2)^{1/2}\big).
\end{aligned}
\ee
 When $s=1$, we have $v(x)=x-x^{(1)}$. Let $\mathcal J_v(x)$ denote the Jacobian matrix of $v$ at $x$.
 For the degree and coefficient norm estimates below,
 choose an integer $D_2$ and a constant $B$ as follows:
\be\label{eq:divdata}
 D_2\ge\deg r, \quad B=1+\max_{2\le j\le n}\|b_j\|_1,
\ee
with the convention that $B=1$ when $n=1$.
By Lemma~\ref{lem:cut}(ii), we have $D_2\ge\deg r\ge2$ and $\|r\|_1>0$.

\begin{lemma}\label{lem:distancev}
Let $v(x)$ be  as in \reff{eq:v}. Then, $v(x)=0$ if and only if $x\in X^*$. Moreover, we have
\be\label{eq:distancev}
 C_v^{-1}\dist(x,X^*)\le\|v(x)\|\le s|v|_1\dist(x,X^*)\quad \forall\, x\in\bbB^n.
\ee
\end{lemma}

\begin{proof}
If $v(x)=0$, then $L(x_1)=0$, so $x_1=a_i$ for some
$i\in\{1,\ldots,s\}$. It follows that
$x_j=b_j(a_i)=x_j^{(i)}$ for $j=2,\ldots,n$.
Conversely, by construction, $v(x^{(i)})=0$ for every
$i=1,\ldots,s$. Since $\deg v_j\le s$ for $j=1,\ldots,n$,
 it follows from Lemma~\ref{lem:polynomial-estimates} that
 $\|\nabla v_j(x)\|\le s\|v_j\|_1$ on $\bbB^n$.
 Hence, for every $x\in\bbB^n$, we have  
\be\label{est:Jv}
\begin{aligned}
	\|\mathcal J_v(x)\|_2
	&\le\|\mathcal J_v(x)\|_F
	=\Big(\sum_{j=1}^n\|\nabla v_j(x)\|^2\Big)^{1/2}\\
	&\le\sum_{j=1}^n\|\nabla v_j(x)\|
	\le s\sum_{j=1}^n\|v_j\|_1=s|v|_1.
\end{aligned}
\ee
Fix $x\in\bbB^n$ and choose $x^*\in X^*$ such that
$\|x-x^*\|=\dist(x,X^*)$.
Since $v(x^*)=0$ and the line segment joining $x^*$ and $x$
lies in $\bbB^n$, it follows from Taylor's formula with integral remainder
and \reff{est:Jv} that
\begin{align*}
	\|v(x)\|
	&=\left\|\int_0^1
	\mathcal J_v(x^*+t(x-x^*))(x-x^*)\,dt\right\|\\
	&\le\int_0^1
	\|\mathcal J_v(x^*+t(x-x^*))\|_2\|x-x^*\|\,dt\le s|v|_1\dist(x,X^*).
\end{align*}
This proves the upper bound in \reff{eq:distancev}.

For the lower bound, choose $i$ such that
$|x_1-a_i|=\min_{1\le k\le s}|x_1-a_k|$.
For every $k\ne i$, we have
\[
\zeta\le |a_i-a_k|
\le |x_1-a_i|+|x_1-a_k|
\le 2|x_1-a_k|.
\]
Consequently,
\[
|v_1(x)|=|x_1-a_i|\prod_{k\ne i}|x_1-a_k|
\ge (\zeta/2)^{s-1}|x_1-a_i|,
\]
which implies that
$
|x_1-a_i|\le(2/\zeta)^{s-1}|v_1(x)|.
$
This inequality also holds when $s=1$.
Since $|b_j'(t)|\le\|b_j'\|_1$ for all $t\in[-1,1]$
and $x_1,a_i\in[-1,1]$, it follows from the mean value
theorem that
\[
|b_j(x_1)-b_j(a_i)|
\le\|b_j'\|_1|x_1-a_i|,\quad j=2,\ldots,n.
\]
Note that $b_j(a_i)=x_j^{(i)}$ for $j=2,\ldots,n$,
so that
\[
x_j-x_j^{(i)}=\bigl(x_j-b_j(x_1)\bigr)+\bigl(b_j(x_1)-b_j(a_i)\bigr)=v_j(x)+b_j(x_1)-b_j(a_i).
\]
By the triangle inequality, we have
\begin{align*}
	\dist(x,X^*)
	&\le\|x-x^{(i)}\|\\
	&\le\Big(|x_1-a_i|^2+\sum_{j=2}^n v_j(x)^2\Big)^{1/2}
	+\Big(\sum_{j=2}^n|b_j(x_1)-b_j(a_i)|^2\Big)^{1/2}\\
	&\le(2/\zeta)^{s-1}\|v(x)\|
	+\Big(\sum_{j=2}^n\|b_j'\|_1^2\Big)^{1/2}|x_1-a_i|\\
    &\le(2/\zeta)^{s-1}
    \big(1+(\textstyle\sum_{j=2}^n\|b_j'\|_1^2)^{1/2}\big)
    \|v(x)\|=C_v\|v(x)\|,
\end{align*}
where the third inequality uses $(2/\zeta)^{s-1}\ge1$.
This proves the lower bound in \reff{eq:distancev}.

\end{proof}

The following lemma gives a quadratic representation of $r$
in terms of $v$, with a coefficient matrix that is positive definite at every minimizer.

\begin{lemma}\label{lem:divide}
Let $r$ and $v$ be as in \reff{eq:r_2} and \reff{eq:v},
respectively. Then there exists a symmetric polynomial matrix
$A\in\mR[x]^{n\times n}$ satisfying the following properties:
\bit
\item[(i)]
\be\label{eq:Av}
 r=v^{\rm T}Av,\quad
 A(x^{(i)})\succeq\frac{\theta}{4s^2|v|_1^2}I_n
 \quad(1\le i\le s).
\ee

\item[(ii)] The degree and coefficient norm of $A$ satisfy
\be\label{eq:divcost}
	\deg A\le sD_2,\quad
	|A|_1\le\|r\|_1(sD_2)^{2s}B^{2D_2-2}.
\ee
\eit
\end{lemma}

\begin{proof}
(i) 
Consider the  polynomial map
\[
\Phi(x)=
\bigl(x_1,x_2-b_2(x_1),\ldots,x_n-b_n(x_1)\bigr),
\]
whose inverse is
\be\label{eq:triangular}
\Phi^{-1}(z)=
\bigl(z_1,z_2+b_2(z_1),\ldots,z_n+b_n(z_1)\bigr).
\ee
Since $b_j(a_i)=x_j^{(i)}$ for $j=2,\ldots,n$, we have
$\Phi(x^{(i)})=(a_i,0,\ldots,0)$ for $i=1,\ldots,s$.
Expanding $\widehat r:=r\circ\Phi^{-1}$ as a polynomial
in $z_2,\ldots,z_n$ with coefficients in $\mR[z_1]$,
we can write
\[
\widehat r(z)=\varphi_0(z_1)
+\sum_{j=2}^n\varphi_j(z_1)z_j
+\sum_{2\le j\le k\le n}\varphi_{jk}(z)z_jz_k,
\]
where $\varphi_0,\varphi_j\in\mR[z_1]$ and
$\varphi_{jk}\in\mR[z]$.
For each monomial of $\widehat r$ of degree at least two
in $z_2,\ldots,z_n$, we factor out exactly one quadratic
monomial $z_jz_k$ and assign the remaining factor to
$\varphi_{jk}$. In this way, the summands in the above
expansion have pairwise disjoint monomial supports.
Consequently,
\be\label{eq:rtilde-norm}
\|\widehat r\|_1=\|\varphi_0\|_1
+\sum_{j=2}^n\|\varphi_j\|_1
+\sum_{2\le j\le k\le n}\|\varphi_{jk}\|_1.
\ee
By Lemma~\ref{lem:cut}, we have $r(x^{(i)})=0$ and
$\nabla r(x^{(i)})=0$ for $i=1,\ldots,s$.
Since $\Phi^{-1}(a_i,0,\ldots,0)=x^{(i)}$, it follows
from the chain rule that
\[
\widehat r(a_i,0,\ldots,0)=0,\qquad
\nabla\widehat r(a_i,0,\ldots,0)=0.
\]
Note that
\[
\begin{aligned}
	\varphi_0(z_1)=\widehat r(z_1,0,\ldots,0),\quad 
	\varphi_0'(z_1)=\partial_1\widehat r(z_1,0,\ldots,0),\\
	\varphi_j(z_1)=\partial_j\widehat r(z_1,0,\ldots,0)
	\quad(j=2,\ldots,n).
\end{aligned}
\]
Hence, for every $i=1,\ldots,s$, we have
\[
\varphi_0(a_i)=\varphi_0'(a_i)=0,\quad
\varphi_j(a_i)=0\quad(j=2,\ldots,n).
\]
This implies that $(z_1-a_i)^2$ divides $\varphi_0$
and $z_1-a_i$ divides $\varphi_j$ for $j=2,\ldots,n$.
Since $a_1,\ldots,a_s$ are pairwise distinct,
$L^2$ divides $\varphi_0$ and $L$ divides $\varphi_j$
for $j=2,\ldots,n$.

Define the symmetric polynomial matrix
$\widehat A\in\mR[z]^{n\times n}$ by
\be\label{eq:Ablock}
\begin{aligned}
	\widehat A_{11}(z)=\frac{\varphi_0(z_1)}{L(z_1)^2},\quad \widehat A_{jj}(z)=\varphi_{jj}(z)~~(2\le j\le n),\\
	\widehat A_{1j}(z)=\widehat A_{j1}(z)
	=\frac{\varphi_j(z_1)}{2L(z_1)}~~(2\le j\le n),\\
	\widehat A_{jk}(z)=\widehat A_{kj}(z)
	=\tfrac12\varphi_{jk}(z)~~(2\le j<k\le n).
\end{aligned}
\ee
Since
$v(\Phi^{-1}(z))=(L(z_1),z_2,\ldots,z_n)^{\rm T}$,
it follows from \reff{eq:Ablock} that
{\small 
\[
v(\Phi^{-1}(z))^{\rm T}\widehat A(z)v(\Phi^{-1}(z))=\varphi_0(z_1)+\sum_{j=2}^n\varphi_j(z_1)z_j
	+\sum_{2\le j\le k\le n}\varphi_{jk}(z)z_jz_k=\widehat r(z).
\]
}
Define
\be\label{eq:Areturn}
 A(x):=\widehat A(\Phi(x)).
\ee
Substituting $z=\Phi(x)$ into the above identity yields
\[
r(x)=\widehat r(\Phi(x))=v(\Phi^{-1}(\Phi(x)))^{\rm T}\widehat A(\Phi(x))
  v(\Phi^{-1}(\Phi(x)))=v(x)^{\rm T}A(x)v(x).
\]
When $n=1$, the construction reduces to
$A_{11}(x_1)=r(x_1)/L(x_1)^2$.

It remains to establish the positive definiteness of $A$
at every minimizer. Since $A$ is symmetric, differentiating
$r=v^{\rm T}Av$ twice yields
{\small 
\[
\begin{aligned}
	\nabla^2r(x)
	={}&2\mathcal J_v(x)^{\rm T}A(x)\mathcal J_v(x)
	+2\sum_{j,k=1}^n A_{jk}(x)v_k(x)\nabla^2v_j(x)\\
	&+2\sum_{j,k=1}^n v_k(x)
	\Big(
	\nabla v_j(x)\nabla A_{jk}(x)^{\rm T}
	+\nabla A_{jk}(x)\nabla v_j(x)^{\rm T}
	\Big)\\
	&+\sum_{j,k=1}^n
	v_j(x)v_k(x)\nabla^2A_{jk}(x).
\end{aligned}
\]
}
For every minimizer $x^{(i)}\in X^*$, we have
$v(x^{(i)})=0$. Consequently,
\[
\nabla^2r(x^{(i)})
=2\mathcal J_v(x^{(i)})^{\rm T}
A(x^{(i)})\mathcal J_v(x^{(i)}).
\]
Since $\nabla^2r(x^{(i)})\succeq\frac{\theta}{2}I_n$
by Lemma~\ref{lem:cut}, the above identity implies that
$\mathcal J_v(x^{(i)})$ is nonsingular.
Moreover, for every $w\in\mR^n$, we have
{\small 
\[
w^{\rm T}\mathcal J_v(x^{(i)})^{\rm T}
A(x^{(i)})\mathcal J_v(x^{(i)})w=\frac12w^{\rm T}\nabla^2r(x^{(i)})w\ge\frac{\theta}{4}\|w\|^2\ge\frac{\theta}{4s^2|v|_1^2}\|\mathcal J_v(x^{(i)})w\|^2,
\]
}
where the last inequality follows from \reff{est:Jv}.
Since $\mathcal J_v(x^{(i)})$ is nonsingular, it follows that
$A(x^{(i)})\succeq\frac{\theta}{4s^2|v|_1^2}I_n$.

(ii)
For $2\le j\le n$, since $\deg b_j\le s-1$ and the
monomial supports of $x_j$ and $b_j(x_1)$ are disjoint,
we have
\[
\deg(x_j\pm b_j(x_1))\le s,\quad
\|x_j\pm b_j(x_1)\|_1=1+\|b_j\|_1\le B.
\]
The first coordinate of both $\Phi$ and $\Phi^{-1}$
has degree and coefficient norm equal to one.
Thus every coordinate of these maps has degree at most
$s$ and coefficient norm at most $B$.
Applying Lemma~\ref{lem:polynomial-composition} to
$\widehat r=r\circ\Phi^{-1}$ gives
$\deg\widehat r\le sD_2$ and
$\|\widehat r\|_1\le B^{D_2}\|r\|_1$.

We first estimate the degree of $A$.
Under the substitution $x=\Phi^{-1}(z)$, each monomial
$x^\alpha$ of $r$ becomes
$z_1^{\alpha_1}
\prod_{j=2}^n(z_j+b_j(z_1))^{\alpha_j}$.
Expanding this expression by the binomial theorem gives
terms proportional to $z_1^{\alpha_1}
\prod_{j=2}^n z_j^{k_j}b_j(z_1)^{\alpha_j-k_j}~(0\le k_j\le\alpha_j).$ 
Let $\ell=\sum_{j=2}^n k_j$. Since $|\alpha|\le D_2$
and $\deg b_j\le s-1$, the degree of each such
nonzero term in $z_1$ is at most
\[
\alpha_1+s\sum_{j=2}^n(\alpha_j-k_j)
\le s(|\alpha|-\ell)\le s(D_2-\ell).
\]
Consequently, every monomial of $\widehat r$ of total
degree $\ell$ in $z_2,\ldots,z_n$ has degree at most
$s(D_2-\ell)$ in $z_1$. In particular, taking $\ell=0$
and $\ell=1$, respectively, we obtain
\[
\deg\varphi_0\le sD_2,\qquad
\deg\varphi_j\le s(D_2-1)\quad(2\le j\le n).
\]
Since $\deg L=s$ and the first coordinate of $\Phi(x)$
is $x_1$, it follows from \reff{eq:Ablock} that
\[
\begin{aligned}
	\deg A_{11}&\le sD_2-2s=s(D_2-2),\\
	\deg A_{1j}=\deg A_{j1}
	&\le s(D_2-1)-s=s(D_2-2)
	\quad(2\le j\le n).
\end{aligned}
\]
For $2\le j\le k\le n$, consider a monomial $z^\alpha$
of $\varphi_{jk}$. Since the monomial $z^\alpha z_jz_k$
appears in $\widehat r$, the preceding degree estimate
implies that
$
\alpha_1\le s\left(D_2-2-\sum_{t=2}^n\alpha_t\right).
$
Under the substitution $z=\Phi(x)$, the monomial
$z^\alpha$ becomes
$
x_1^{\alpha_1}
\prod_{t=2}^n(x_t-b_t(x_1))^{\alpha_t},
$
whose degree is at most
$
\alpha_1+s\sum_{t=2}^n\alpha_t\le s(D_2-2).
$
Consequently, $\deg A_{jk}\le s(D_2-2)$ for
$2\le j,k\le n$. Combining the above estimates yields
$\deg A\le sD_2.$

We next estimate the coefficient norm of $A$.
Recall that $\deg\widehat r\le sD_2$ and $|a_i|\le1$
for $i=1,\ldots,s$.
Since division by $L^2$ and $L$ involves $2s$ and $s$
successive linear divisions, respectively, it follows
from repeated applications of Lemma~\ref{lem:linear-division}
that
\[
\left\|\frac{\varphi_0}{L^2}\right\|_1
\le(sD_2)^{2s}\|\varphi_0\|_1,\quad
\left\|\frac{\varphi_j}{L}\right\|_1
\le(sD_2)^s\|\varphi_j\|_1
\quad(2\le j\le n).
\]
Note that the entries in the first row and column
of $\widehat A$ depend only on $z_1$. Since the first
coordinate of $\Phi(x)$ is $x_1$, their coefficient
norms are unchanged under the substitution $z=\Phi(x)$. For $2\le j\le k\le n$, recall from the preceding
degree estimates that every monomial $z^\alpha$
of $\varphi_{jk}$ satisfies
$\sum_{t=2}^n\alpha_t\le D_2-2$.
Since $\|x_t-b_t(x_1)\|_1\le B$ for $t=2,\ldots,n$,
we have
\[
\|z^\alpha\circ\Phi\|_1
=\|x_1^{\alpha_1}
\prod_{t=2}^n(x_t-b_t(x_1))^{\alpha_t}\|_1
\le B^{\sum_{t=2}^n\alpha_t}
\le B^{D_2-2}.
\]
Applying this estimate to each monomial of $\varphi_{jk}$
gives $\|\varphi_{jk}\circ\Phi\|_1
\le B^{D_2-2}\|\varphi_{jk}\|_1$ for
$2\le j\le k\le n$.
By the definitions of $\widehat A$ and $A$ and the
above estimates, we have
\begin{align*}
	|A|_1
	&=\left\|\frac{\varphi_0}{L^2}\right\|_1
	+\sum_{j=2}^n\left\|\frac{\varphi_j}{L}\right\|_1
	+\sum_{2\le j\le k\le n}
	\|\varphi_{jk}\circ\Phi\|_1\\
	&\le(sD_2)^{2s}\|\varphi_0\|_1
	+(sD_2)^s\sum_{j=2}^n\|\varphi_j\|_1
	+B^{D_2-2}\sum_{2\le j\le k\le n}
	\|\varphi_{jk}\|_1\\
	&\le(sD_2)^{2s}B^{D_2-2}
	(\|\varphi_0\|_1+\sum_{j=2}^n\|\varphi_j\|_1
	+\sum_{2\le j\le k\le n}\|\varphi_{jk}\|_1)\\
	&=(sD_2)^{2s}B^{D_2-2}\|\widehat r\|_1\le\|r\|_1(sD_2)^{2s}B^{2D_2-2},
\end{align*}
where the second inequality uses $sD_2\ge1$, $B\ge1$
and $D_2\ge2$, and the second equality follows from
\reff{eq:rtilde-norm}.
This proves \reff{eq:divcost}.
\end{proof}

The polynomial matrix $A$ constructed in
Lemma~\ref{lem:divide} need not be positive definite on $X$
(see Example~\ref{ex:factor-matrix} below).
We next modify $A$ to obtain a positive definite matrix
representation of $r$ on $X$.
Define
\be\label{eq:multiargs}
\mu=\frac{\min\{\theta,\Delta_\rho\}}{16s^2|v|_1^2},
\quad
\tau_H=\frac{4C_v^2s^2|v|_1^2(\deg A)^2|A|_1^3}
{\theta\mu}.
\ee
Let $H$ be the symmetric polynomial matrix
\be\label{eq:H}
H=A+\tau_H(\|v\|^2I_n-vv^{\rm T}).
\ee
The following lemma establishes the desired properties
of $H$ and gives bounds on its degree and coefficient norm.

\begin{lemma}\label{lem:trans}
Let $r$ and $H$ be defined by \reff{eq:r_2} and \reff{eq:H},
respectively. Then, we have
$r=v^{\rm T}Hv$ and $H(x)\succeq\mu I_n$ for all $x\in X$.
Moreover, the degree and coefficient norm of $H$ satisfy
\be\label{eq:Hsize}
\deg H\le\max\{\deg A,2s\},\qquad
|H|_1\le |A|_1+n \tau_H|v|_1^2.
\ee
\end{lemma}

\begin{proof}
By the definition of $H$, we have
\[
 v^{\rm T}Hv
 =v^{\rm T}Av+\tau_H\bigl(\|v\|^4-(v^{\rm T}v)^2\bigr)
 =v^{\rm T}Av=r.
\]
Next, we show that $H(x)\succeq\mu I_n$ for every $x\in X$. 
If $\deg A=0$, then $\tau_H=0$ and $H=A$ is constant, so
the conclusion follows from \reff{eq:Av}. Suppose that $\deg A>0$ and let
\[
\varrho=\frac{\theta}
{8s^2|v|_1^2(\deg A)|A|_1}.
\]
Fix $x\in X$ and choose $x^*\in X^*$ such that
$\|x-x^*\|=\dist(x,X^*)$.
By \reff{eq:Av} and Lemma~\ref{lem:polynomial-estimates}(ii),
we have
\begin{align*}
	A(x)
	&=A(x^*)+(A(x)-A(x^*))\\
	&\succeq\left(\frac{\theta}{4s^2|v|_1^2}
	-\|A(x)-A(x^*)\|_2\right)I_n\succeq\left(\frac{\theta}{4s^2|v|_1^2}
	-(\deg A)|A|_1\|x-x^*\|\right)I_n.
\end{align*}
If $\dist(x,X^*)\le\varrho$,
it follows from the preceding estimate and the definition of $\varrho$ that
\[
H(x)\succeq A(x)
\succeq\frac{\theta}{8s^2|v|_1^2}I_n
\succeq2\mu I_n.
\]
Now suppose that $\dist(x,X^*)>\varrho$.
By \reff{eq:distancev}, we have $v(x)\neq0$.
Combining \reff{eq:distancev} with \reff{eq:r2growth} gives
\[
\frac{v(x)^{\rm T}A(x)v(x)}{\|v(x)\|^2}
=\frac{r(x)}{\|v(x)\|^2}
\ge\frac{\min\{\theta,\Delta_\rho\}}{8s^2|v|_1^2}
=2\mu.
\]
Let
$
\bar A=A(x)-\mu I_n+
(\deg A)|A|_1(\|x-x^*\|-\varrho)I_n.
$
By the preceding lower bound for $A(x)$ and the
definition of $\varrho$, we have
$\bar A\succeq\mu I_n$.
By \reff{eq:Av} and Lemma~\ref{lem:polynomial-estimates}(ii),
\be\label{eq:Adata}
|A|_1\ge\|A(x^*)\|_2\ge\frac{\theta}{4s^2|v|_1^2}.
\ee
Hence $(\deg A)\varrho\le1/2$, and we have
\begin{align*}
	\bar A+\mu I_n
	\preceq |A|_1
	\bigl(1+(\deg A)(\|x-x^*\|-\varrho)\bigr)I_n\preceq
	\frac{|A|_1(\|x-x^*\|+\varrho)}{2\varrho}I_n.
\end{align*}
For an arbitrary $h\in\re^n$, write $h=tv(x)+u$,
where $t\in\re$, $u\in\re^n$ and $u^{\rm T}v(x)=0$.
Then $\|h\|^2=t^2\|v(x)\|^2+\|u\|^2$, and  we have
\begin{align*}
	v(x)^{\rm T}\bar A v(x)
	&=v(x)^{\rm T}(A(x)-\mu I_n)v(x)+(\deg A)|A|_1(\|x-x^*\|-\varrho)\|v(x)\|^2\\
	&\le
	\left(1+\frac{(\deg A)|A|_1(\|x-x^*\|-\varrho)}{\mu}\right)
	v(x)^{\rm T}(A(x)-\mu I_n)v(x),
\end{align*}
where the inequality follows from
$v(x)^{\rm T}(A(x)-\mu I_n)v(x)\ge\mu\|v(x)\|^2$.
By the Cauchy--Schwarz inequality, we have
\begin{align*}
	&2t\,v(x)^{\rm T}A(x)u
	=2t\,v(x)^{\rm T}\bar A u\ge-2|t|\sqrt{v(x)^{\rm T}\bar A v(x)}
	\sqrt{u^{\rm T}\bar A u}\\
	&\quad \ge-2|t|\sqrt{v(x)^{\rm T}(A(x)-\mu I_n)v(x)}
	\sqrt{\left(1+\frac{(\deg A)|A|_1
			(\|x-x^*\|-\varrho)}{\mu}\right)u^{\rm T}\bar A u}\\
	&\quad \ge-t^2v(x)^{\rm T}(A(x)-\mu I_n)v(x)-
	\left(1+\frac{(\deg A)|A|_1
		(\|x-x^*\|-\varrho)}{\mu}\right)u^{\rm T}\bar A u,
\end{align*}
where the last inequality follows from Young's inequality.
It follows that
{\small 
\begin{align*}
	& h^{\rm T}H(x)h
	=t^2v(x)^{\rm T}A(x)v(x)
	+2t\,v(x)^{\rm T}A(x)u+u^{\rm T}A(x)u
	+\tau_H\|v(x)\|^2\|u\|^2\\
	&\quad \ge\mu t^2\|v(x)\|^2+u^{\rm T}A(x)u
	+\tau_H\|v(x)\|^2\|u\|^2-
	\left(1+\frac{(\deg A)|A|_1(\|x-x^*\|-\varrho)}{\mu}\right)
	u^{\rm T}\bar A u\\
	&\quad=\mu t^2\|v(x)\|^2+\mu\|u\|^2+\tau_H\|v(x)\|^2\|u\|^2-
	\frac{(\deg A)|A|_1(\|x-x^*\|-\varrho)}{\mu}
	u^{\rm T}(\bar A+\mu I_n)u\\
	&\quad\ge\mu\|h\|^2+
	\left(\tau_H\|v(x)\|^2-
	\frac{(\deg A)|A|_1^2(\|x-x^*\|^2-\varrho^2)}
	{2\mu\varrho}\right)\|u\|^2\\
	&\quad\ge\mu\|h\|^2+
	\left(\tau_H-
	\frac{C_v^2(\deg A)|A|_1^2}{2\mu\varrho}\right)
	\|v(x)\|^2\|u\|^2=\mu\|h\|^2.
\end{align*}
}
Here the second inequality follows from the upper bound
for $\bar A+\mu I_n$, the third from \reff{eq:distancev},
and the last equality from the definitions of
$\varrho$ and $\tau_H$.
Thus, $H(x)\succeq\mu I_n$ for every $x\in X$.

Finally, since $\deg v_j\le s$ for $j=1,\ldots,n$,
we have $\deg H\le\max\{\deg A,2s\}$.
To estimate the coefficient norm of $H$, note that
the diagonal entries of $\|v\|^2I_n-vv^{\rm T}$
are $\sum_{k\ne j}v_k^2$, while its off-diagonal
entries are $-v_jv_k$. Thus,
\begin{align*}
	\big|\|v\|^2I_n-vv^{\rm T}\big|_1
	&\le(n-1)\sum_{j=1}^n\|v_j\|_1^2
	+2\sum_{1\le j<k\le n}\|v_j\|_1\|v_k\|_1\\
	&=\sum_{1\le j<k\le n}
	(\|v_j\|_1+\|v_k\|_1)^2\\
	&\le |v|_1\sum_{1\le j<k\le n}
	(\|v_j\|_1+\|v_k\|_1)=(n-1)|v|_1^2.
\end{align*}
Consequently, we have
\[
|H|_1
\le |A|_1+\tau_H\big|\|v\|^2I_n-vv^{\rm T}\big|_1
\le |A|_1+n\tau_H|v|_1^2.
\]
\end{proof}

\smallskip\noindent

The positive definiteness of $A$ at the minimizers
in Lemma~\ref{lem:divide} does not guarantee its
positive definiteness on the entire feasible set $X$.
The following example illustrates this issue and
the role of the correction in \reff{eq:H}.

\begin{example}\label{ex:factor-matrix}
	Consider the problem
	\[
	\left\{\baray{rl}
	\min & \big(x_1(x_1-1/2)+x_2-x_1-(x_2-x_1)^2\big)^2
	+(x_2-x_1)^2\\
	\st & 1-x_1^2-x_2^2\ge0.
	\earay\right.
	\]
	Clearly, $f_{\min}=0$ and the two minimizers
are $(0,0)$ and $(1/2,1/2)$.
Both minimizers lie in the interior of $\bbB^2$,
so the LICQ and SC hold vacuously and the corresponding
KKT multipliers are zero.
One can verify that the Hessian of $f$ is positive
definite at both minimizers, so the SOSC also holds.
Hence, the constructions in Section~\ref{sec:proof}
give $r_0=r_1=r=f$.

	Since $b_2(t)=t$, the polynomial vector $v$ in
	\reff{eq:v} is given by
	\[
	v(x)=\begin{bmatrix}
		x_1(x_1-1/2)\\
		x_2-x_1
	\end{bmatrix}.
	\]
	Under the substitution
	$z_1=x_1$ and $z_2=x_2-x_1$, we have
	\[
	\begin{aligned}
		\widehat r(z)
		=\big(z_1(z_1-1/2)+z_2-z_2^2\big)^2+z_2^2&=z_1^2(z_1-1/2)^2+2z_1(z_1-1/2)z_2\\
		&\quad +\big(2-2z_1(z_1-1/2)-2z_2+z_2^2\big)z_2^2.
	\end{aligned}
	\]
	The constructions in \reff{eq:Ablock} and
	\reff{eq:Areturn} yield
	\[
	\widehat A(z)=
	\begin{bmatrix}
		1&1\\
		1&2-2z_1(z_1-1/2)-2z_2+z_2^2
	\end{bmatrix}
	\]
	and
	\[
	A(x)=
	\begin{bmatrix}
		1&1\\
		1&2-2x_1(x_1-1/2)-2(x_2-x_1)+(x_2-x_1)^2
	\end{bmatrix}.
	\]
	At both minimizers, we have
	\[
	A(x^{(i)})=\begin{bmatrix}1&1\\1&2\end{bmatrix}
	\succ0,\quad i=1,2.
	\]
	However, at the feasible point $\bar x=(-1,0)$, we have
\[
A(\bar x)=
\begin{bmatrix}1&1\\1&-2\end{bmatrix},
\]
which is indefinite. Thus, $A$ can be indefinite at feasible points
away from the minimizers.
	
We next illustrate how the correction in \reff{eq:H}
ensures global positive definiteness.
In this example, it suffices to take $\tau_H=2$ in \reff{eq:H}, i.e.,
	\[
	H=A+2(\|v\|^2I_2-vv^{\rm T}).
	\]
	By construction, $v^{\rm T}Hv=r$. Moreover,
	$H_{11}(x)=1+2(x_2-x_1)^2>0$ and
	\[
	\begin{aligned}
		\det H(x)
		&=\det A(x)+2r(x)=2\Big(x_1(x_1-1/2)+x_2-x_1
		-(x_2-x_1)^2-\frac12\Big)^2\\
		&\qquad\qquad\qquad\qquad\qquad+\frac12+(x_2-x_1)^2
		\ge\frac12.
	\end{aligned}
	\]
	Hence, $H$ is positive definite on $\mR^2$,
	and in particular on $X$. Thus, the correction ensures global positive
definiteness while preserving the representation
$r=v^{\rm T}Hv$.
\end{example}

\section{Quantitative bounds for the matrix representation}\label{sec:quantitative}

This section carries out Step~3 of the proof sketch. We first choose an orthogonal transformation of variables
such that the transformed minimizers have pairwise distinct first coordinates, allowing us to apply the constructions in the preceding sections. We then derive explicit bounds on the degrees and coefficient
norms of the polynomials involved in these constructions.
In particular, we bound $\deg\widetilde H$ and
$|\widetilde H|_1/\widetilde\mu$ in terms of the
quantitative parameters in \reff{eq:inputs}.

 For $s\ge2$, by
Lemma~\ref{lem:separating}, we can choose an
orthogonal matrix $U\in\mR^{n\times n}$ such that
the first coordinates of the points
$Ux^{(1)},\ldots,Ux^{(s)}$ are pairwise distinct,
with their separation bounded below in terms of
$\eta_{X^*}$. For $s=1$, take $U=I_n$.
Under the orthogonal transformation $y=Ux$, \reff{eq:pop} is equivalent to
\begin{equation}\label{eq:1pop}
	\left\{\begin{array}{rl}
		\min&\widetilde f(y)\\
		\st&\widetilde c_j(y)=0\quad(j\in\mathcal E),\\
		&\widetilde c_j(y)\ge0\quad(j\in\mathcal I),
	\end{array}\right.
\end{equation}
where $\widetilde f(y)=f(U^{\rm T}y)$ and
$\widetilde c_j(y)=c_j(U^{\rm T}y)$.
The feasible set of \reff{eq:1pop} is $\widetilde X=UX$. Since $U$ is invertible, the optimal value of \reff{eq:1pop} is also $f_{\min}$, and its minimizers are $Ux^{(1)},\dots, Ux^{(s)}$. 
Applying the constructions in Sections~\ref{sec:proof}
and~\ref{sec:divide} to the transformed problem
\reff{eq:1pop}, we obtain the corresponding polynomials
$\widetilde q_j,\widetilde\psi_j,\widetilde s_1,
\widetilde r_1,\widetilde\omega,\widetilde r$,
the polynomial vector $\widetilde v$, and the symmetric
polynomial matrices $\widetilde A,\widetilde H$. Throughout this section, we use a tilde to distinguish
quantities associated with the transformed problem
from their counterparts for the original problem
\reff{eq:pop}, whenever necessary.

We first compare the input bounds and quantitative
optimality parameters for the original and transformed
problems. 
Denote the degree and coefficient bounds of the input data by
\begin{equation}\label{eq:degcoeff}
\begin{aligned}
d&=\max\{\deg f,\deg c_j~(j\in\mathcal E\cup\mathcal I)\},\\
C&\ge\max\{1,\|f-f_{\min}\|_1,
\|c_j\|_1~(j\in\mathcal E\cup\mathcal I)\}.
\end{aligned}
\end{equation}
For $s\ge2$, denote the minimum pairwise distance between
minimizers by
\[
\eta_{X^*}:=\min_{i<j}\|x^{(i)}-x^{(j)}\|.
\]
For $s=1$, set $\eta_{X^*}=1$. Recall that the local parameters
$\alpha_i,\beta_i,\theta_i,M_i$ are chosen at the
minimizers in \reff{local:par}, while the uniform
parameters $\alpha,\beta,\theta,M$ and the correction
parameter $\tau$ are defined in \reff{def:alphabeta}
and \reff{def:t}, respectively.

Since $\deg f=\deg \widetilde f$ and $\deg c_j=\deg \widetilde c_j$, we have 
$d=\max\{\deg \widetilde f,\deg \widetilde c_j\}$, 
and it follows from Lemma~\ref{rem:rotation} that 
\begin{equation}\label{eq:coeffrotation}
	\widetilde C:=\max\{1,\|\widetilde f-f_{\min}\|_1, \max_j\|\widetilde c_j\|_1\}
	\le n^{d/2}C.
\end{equation}
For each minimizer $x^{(i)}$ of \reff{eq:pop}, let
$y^{(i)}=Ux^{(i)}$ be the corresponding minimizer of
\reff{eq:1pop}.
We next show that the parameters
$\alpha_i,\beta_i,\theta_i$, and $M_i$ chosen in
\reff{local:par} for $x^{(i)}$ are also valid for $y^{(i)}$.
Since $\widetilde c_j(y^{(i)})=c_j(x^{(i)})$,
the active constraint index sets coincide, i.e., $\widetilde J(y^{(i)})=J(x^{(i)}),
\widetilde I_{y^{(i)}}=I_{x^{(i)}}$. 
By the chain rule,
\[
\begin{aligned}
	&\nabla\widetilde f(y^{(i)})
	=U\nabla f(x^{(i)}), \quad \nabla\widetilde c_j(y^{(i)})=U\nabla c_j(x^{(i)})\, \,(j\in\mathcal E\cup\mathcal I),\\
	&\nabla^2\widetilde f(y^{(i)})
	=U\nabla^2 f(x^{(i)})U^{\rm T}, \quad  \nabla^2\widetilde c_j(y^{(i)})
	=U\nabla^2 c_j(x^{(i)})U^{\rm T}\,\, (j\in\mathcal E\cup\mathcal I).
\end{aligned}
\]
Consequently,
\[
\nabla\widetilde c_{\widetilde J(y^{(i)})}(y^{(i)})^{\rm T}
\nabla\widetilde c_{\widetilde J(y^{(i)})}(y^{(i)})=
\nabla c_{J(x^{(i)})}(x^{(i)})^{\rm T}
\nabla c_{J(x^{(i)})}(x^{(i)})
\succeq\alpha_i^2 I_{|J(x^{(i)})|},
\]
and
{\small 
\[
\nabla\widetilde f(y^{(i)})=U\nabla f(x^{(i)})=U\sum_{j\in J(x^{(i)})}
\lambda_j(x^{(i)})\nabla c_j(x^{(i)})=\sum_{j\in\widetilde J(y^{(i)})}
\lambda_j(x^{(i)})
\nabla\widetilde c_j(y^{(i)}).
\]
}
Since the LICQ holds at $x^{(i)}$, it also holds at
$y^{(i)}$. By the uniqueness of the KKT multipliers,
it follows from the above identity that
$\widetilde\lambda_j(y^{(i)})=\lambda_j(x^{(i)})$
for all $j\in\mathcal E\cup\mathcal I$.
In particular, $\widetilde\lambda_j(y^{(i)})\ge\beta_i$
for all $j\in\widetilde I_{y^{(i)}}$.
Note that the tangent space at $y^{(i)}$ is $\widetilde T_{y^{(i)}}=UT_{x^{(i)}}$,
and the Lagrangian Hessian satisfies
$\nabla^2\widetilde{\mathscr L}_{y^{(i)}}(y^{(i)})=U\nabla^2\mathscr L_{x^{(i)}}(x^{(i)})U^{\rm T}.
$
Since $U$ is orthogonal,  we have 
\[
\left\|
\nabla^2\widetilde{\mathscr L}_{y^{(i)}}(y^{(i)})
\right\|_2=\left\|
U\nabla^2\mathscr L_{x^{(i)}}(x^{(i)})U^{\rm T}
\right\|_2=\left\|
\nabla^2\mathscr L_{x^{(i)}}(x^{(i)})\right\|_2\le M_i.
\]
Moreover, for every $h\in\widetilde T_{y^{(i)}}$,
we have $U^{\rm T}h\in T_{x^{(i)}}$ and
\[
h^{\rm T}
\nabla^2 \widetilde{\mathscr L}_{y^{(i)}}(y^{(i)})h=
(U^{\rm T}h)^{\rm T}
\nabla^2\mathscr L_{x^{(i)}}(x^{(i)})
(U^{\rm T}h)
\ge\theta_i\|U^{\rm T}h\|^2=\theta_i\|h\|^2.
\]
Therefore, for each $i=1,\ldots,s$, the parameters
$\alpha_i,\beta_i,\theta_i,M_i$ chosen for $x^{(i)}$
also satisfy the conditions in \reff{local:par}
at $y^{(i)}$ for \reff{eq:1pop}.
Hence,  $\alpha,\beta,\theta,M$
in \reff{def:alphabeta}, and consequently  $\tau$ in \reff{def:t}, can be chosen to be
the same for \reff{eq:pop} and \reff{eq:1pop}.

 In view of the above invariance properties, it suffices
 to estimate the KKT multipliers and the constants
 $M,\tau$ for the original problem \reff{eq:pop}.
 For an arbitrary minimizer $x^*$ of \reff{eq:pop}, denote by $\lambda_{J(x^*)}(x^*)$ the subvector of KKT multipliers
 associated with the active constraints at $x^*$. Since $\lambda_j(x^{*})=0$ for $j\notin J(x^{*})$, it follows from \reff{kkteq}, \reff{local:par},
and \reff{def:alphabeta} that
\be \nonumber
 \alpha\|\lambda(x^{*})\|
  =\alpha\|\lambda_{J(x^{*})}(x^{*})\| \le\|\nabla c_{J(x^{*})}(x^{*})\lambda_{J(x^{*})}(x^{*})\| =\|\nabla f(x^{*})\|\le dC,
\ee
where the last inequality follows from Lemma \ref{lem:polynomial-estimates} (iii) and the definition of $C$ in \reff{eq:degcoeff}.  Then, we have 
\be   \label{bound:lambda}
|\lambda_j(x^{*})|\le dC/\alpha\quad (j\in\mathcal E\cup\mathcal I),
\ee 
 and  the Lagrangian Hessian at $x^*$  satisfies
\be\label{eq:LagrangeHessian-bound}
\begin{aligned}
\|\nabla^2\mathscr L_{x^{*}}(x^{*})\|_2&\le \|\nabla^2f(x^{*})\|_2+\sum_{j\in J(x^{*})}|\lambda_j(x^{*})|\|\nabla^2c_j(x^{*})\|_2\\
& \le d(d-1)\|f-f_{\min}\|_1+d(d-1)\sum_{j\in J(x^{*})}|\lambda_j(x^{*})|\|c_j\|_1\\
&\le d(d-1)C (1+\sum_{j\in J(x^{*})}|\lambda_j(x^{*})|) \le d^2C(1+\frac{n dC}{\alpha}),
\end{aligned}
\ee 
where the second inequality follows from Lemma \ref{lem:polynomial-estimates} (iii) and the last inequality follows from \reff{bound:lambda} and the fact that $|J(x^{*})|\le n$.
Since $x^*$ is arbitrary, for both problems
\reff{eq:pop} and \reff{eq:1pop}, we can choose
$M$ in \reff{def:alphabeta} and $\tau$ in \reff{def:t} as
\begin{equation}\label{eq:lmdata}
 M=d^2C\left(1+\frac{ndC}{\alpha}\right),\quad
 \tau=\frac{M+2M^2/\theta+\theta}{4\beta\alpha^2}.
\end{equation}
Set $K_1=d^2(1+nd)$. Since $C/\alpha\ge1$,   $\theta\le1$,
we have $M\ge1$, and
\begin{equation}\label{eq:local-data-multipliers}
M\le K_1\frac{C^2}{\alpha},\quad \tau\le\frac{M^2}{\alpha^2\beta\theta}
\le K_1^2\frac{C^4}{\alpha^4\beta\theta}.
\end{equation}

We now estimate the degrees and coefficient norms of
the polynomials constructed for the transformed problem
\reff{eq:1pop}. Note that the interpolation polynomials are constructed
using the pairwise distinct first coordinates
$y_1^{(1)},\ldots,y_1^{(s)}$.
For $s\ge2$,
Lemma~\ref{lem:separating} gives
\be\label{eq:1sepdata-local}
 \widetilde\zeta:=\min_{i<k}|y_1^{(i)}-y_1^{(k)}|
 \ge\frac{\eta_{X^*}}{s^2\sqrt{2n}}.
\ee
For $s=1$, set $\widetilde\zeta=1$, so that the
inequality in \reff{eq:1sepdata-local} also holds. Since $|y_1^{(i)}|\le1$ and
$|y_1^{(i)}-y_1^{(k)}|\ge\widetilde\zeta$ for $k\ne i$, we have
\begin{equation}\label{bound:Li}
\|\widetilde L_i\|_1
\le\prod_{k\ne i}
\frac{1+|y_1^{(k)}|}{|y_1^{(i)}-y_1^{(k)}|}\le (2/\widetilde\zeta)^{s-1},\,\,\,\,
\|\widetilde L\|_1
\le\prod_{i=1}^s(1+|y_1^{(i)}|)\le2^s.
\end{equation}
Moreover,
\[
 |\widetilde L_i'(y_1^{(i)})|
 =\left|\sum_{k\ne i}\frac1{y_1^{(i)}-y_1^{(k)}}\right|
 \le\frac{s-1}{\widetilde\zeta}.
\]
Substituting the bounds for $\|\widetilde L_i\|_1$ and
$|\widetilde L_i'(y_1^{(i)})|$ into \reff{eq:Hermite} gives
\[
 \|\widetilde E_i\|_1
 \le \bigl(1+2|\widetilde L_i'(y_1^{(i)})|(1+|y_1^{(i)}|)\bigr)\|\widetilde L_i\|_1^2\le \left(1+\frac{4(s-1)}{\widetilde\zeta}\right) \left(\frac{2}{\widetilde\zeta}\right)^{2s-2}.
\]
For $s\ge2$, summing over $i$ and using \reff{eq:1sepdata-local} gives
{\small 
\begin{equation}\label{eq:Hermite-norm-bound}
 \sum_{i=1}^s\|\widetilde E_i\|_1\le s\left(1+\frac{4s^2(s-1)\sqrt{2n}}{\eta_{X^*}}\right)
\left(\frac{2s^2\sqrt{2n}}{\eta_{X^*}}\right)^{2s-2}\le 2s^2\left(\frac{2s^2\sqrt{2n}}{\eta_{X^*}}\right)^{2s-1}.
\end{equation}
}
When $s=1$, we have $\widetilde L_1=\widetilde E_1=1$ and $\eta_{X^*}=1$,
so the same estimate holds.

We next estimate the degrees and coefficient norms of $\widetilde s_1$
and $\widetilde r_1$ to choose the radius $\widetilde\rho$.
Since $\deg\widetilde E_i\le2s-1$ and $\deg\widetilde c_j\le d$,
the weights $\widetilde q_j$ and $\widetilde\psi_j$ in \reff{eq:weights}
each have degree at most $2s-1+d$. It follows from \reff{eq:r1} that
\[
\begin{aligned}
 &\deg(\widetilde q_j^2\widetilde c_j)\le4s+3d-2~~(j\in\mathcal I),\quad 
 \deg(\widetilde\psi_j\widetilde c_j)\le2s+2d-1~~(j\in\mathcal E),\\
 &\deg\widetilde s_1\le4s+3d-2, \quad   
 \deg\widetilde r_1\le4s+3d-2.
\end{aligned}
\]
For the coefficient norms, \reff{bound:lambda} gives
$|\lambda_j(x^{(i)})|\le dC/\alpha$, and \reff{eq:coeffrotation}
and \reff{eq:local-data-multipliers} give
\[
 \tau\widetilde C
 \le n^{d/2}K_1^2\frac{C^5}{\alpha^4\beta\theta}
 \le n^{d/2}K_1^2\left(\frac{C}{\alpha\beta\theta}\right)^5.
\]
Using these estimates and \reff{eq:Hermite-norm-bound} in
\reff{eq:weights}, we obtain
\begin{equation}\label{eq:transformed-local-weights}
\begin{aligned}
 \|\widetilde q_j\|_1
 &\le\sum_{i=1}^s\|\widetilde E_i\|_1\sqrt{\lambda_j(x^{(i)})}(1+\tau\|\widetilde c_j\|_1)\le (\sum_{i=1}^s \|\widetilde E_i\|_1) \sqrt{dC/\alpha}\,(1+\tau\widetilde C)\\
 &\qquad \le 2s^2\sqrt d\,(1+n^{d/2}K_1^2)\left(\frac{2s^2\sqrt{2n}}{\eta_{X^*}}\right)^{2s-1}
\left(\frac C{\alpha\beta\theta}\right)^{11/2}\quad (j\in\mathcal I),\\
 \|\widetilde\psi_j\|_1
 &\le \sum_{i=1}^s \|\widetilde E_i\|_1\bigl(|\lambda_j(x^{(i)})|
 +2\tau\|\widetilde c_j\|_1\bigr)\le (\sum_{i=1}^s \|\widetilde E_i\|_1)
\left(\frac{dC}{\alpha}+2\tau\widetilde C\right)\\
 &\qquad \le 2s^2(d+2n^{d/2}K_1^2)
\left(\frac{2s^2\sqrt{2n}}{\eta_{X^*}}\right)^{2s-1}
\left(\frac{C}{\alpha\beta\theta}\right)^5
      \quad (j\in\mathcal E).
\end{aligned}
\end{equation}
By \reff{eq:r1}, the inequality correction satisfies
\[
\begin{aligned}
 \|\widetilde s_1\|_1
&=\|\sum_{j\in\mathcal I}\widetilde q_j^2\widetilde c_j\|_1
 \le\sum_{j\in\mathcal I}\|\widetilde q_j\|_1^2\|\widetilde c_j\|_1 \le\widetilde C\sum_{j\in\mathcal I}\|\widetilde q_j\|_1^2\\
 &\quad \le 4 n^{d/2} C |\mathcal I|d(1+n^{d/2}K_1^2)^2s^4
       \left(\frac{2s^2\sqrt{2n}}{\eta_{X^*}}\right)^{4s-2}
       \left(\frac C{\alpha\beta\theta}\right)^{11}.
\end{aligned}
\]
Applying the triangle inequality to \reff{eq:r1} and using
\reff{eq:transformed-local-weights}, we obtain
\begin{equation}\label{eq:construction-local-bounds}
\begin{aligned}
 \|\widetilde r_1\|_1
 &\le\|\widetilde f-f_{\min}\|_1+\|\widetilde s_1\|_1+\sum_{j\in\mathcal E}\|\widetilde\psi_j\|_1\|\widetilde c_j\|_1\\
 &\le\widetilde C(1+\sum_{j\in\mathcal E}\|\widetilde\psi_j\|_1)+\|\widetilde s_1\|_1\\
 &\le n^{d/2}Cs^4
\left(\frac{2s^2\sqrt{2n}}{\eta_{X^*}}\right)^{4s-2}
 \left(\frac C{\alpha\beta\theta}\right)^{11}\\
 &\quad\times\Bigl[1+4|\mathcal I|d(1+n^{d/2}K_1^2)^2+2|\mathcal E|(d+2n^{d/2}K_1^2)\Bigr].
\end{aligned}
\end{equation}
In the last inequality we use $s\ge1$,
$2s^2\sqrt{2n}/\eta_{X^*}\ge1$, and $C/(\alpha\beta\theta)\ge1$.

Take $D_1=4s+3d-2$ and set
\begin{equation}\label{eq:main-radius-bound}
\begin{aligned}
& K=4\cdot (4+3d)^3n^{d/2}
    \Bigl[1+4|\mathcal I|d(1+n^{d/2}K_1^2)^2+2|\mathcal E|(d+2n^{d/2}K_1^2)\Bigr],\\
 &\widetilde\rho^{-1}=Ks^7\left(\frac C{\alpha\beta\theta}\right)^{12}\left(\frac{2s^2\sqrt{2n}}{\eta_{X^*}}\right)^{4s-2}.
\end{aligned}
\end{equation}
Then, by the choice of $\widetilde\rho$ in
\reff{eq:main-radius-bound}, we obtain
\begin{align*}
 &\widetilde\rho D_1(D_1-1)(D_1-2)
 \|\widetilde r_1\|_1\le\widetilde\rho D_1^3\|\widetilde r_1\|_1\\
 &\quad\le
 \frac{\widetilde\rho\theta D_1^3Ks^4}{4\cdot (4+3d)^3}
 \left(\frac{C}{\alpha\beta\theta}\right)^{12}
 \left(\frac{2s^2\sqrt{2n}}{\eta_{X^*}}\right)^{4s-2}=\frac{\theta D_1^3}{4(4+3d)^3s^3}
 \le\frac{\theta}{4},
\end{align*}
where the last inequality follows from
$D_1\le(4+3d)s$.
Thus, $\widetilde\rho$ satisfies \reff{def:nD}. Similarly, we have
\begin{equation}\label{eq:local-coefficient-budget}
 2s^2\|\widetilde s_1\|_1
 \le\frac{\alpha\beta\theta}{2(4+3d)^3s}\,\widetilde\rho^{-1}
 \le\widetilde\rho^{-1}.
\end{equation}

Since $\widetilde X^*=UX^*$ and $U$ is orthogonal,
$\dist(Ux,\widetilde X^*)=\dist(x,X^*)$. Thus the objective
separation gaps in the two coordinate systems satisfy
\begin{equation}\label{eq:gaprotation}
 \widetilde\Delta_{\widetilde\rho}
:=\min_{\substack{y\in\widetilde X\\
\dist(y,\widetilde X^*)\ge \widetilde\rho}}
(\widetilde f(y)-f_{\min})=\min_{\substack{x\in X\\\dist(x,X^*)\ge \widetilde\rho}}
(f(x)-f_{\min})=\Delta_{\widetilde\rho}.
\end{equation}
If these sets are empty, both gaps equal one
by convention. For the transformed problem, \reff{eq:manycut} gives
\begin{equation}\label{eq:transformed-cutoff-exponent}
 \widetilde N=\left\lceil\frac{2}{\widetilde\rho^2}
 \ln\max\left\{1,\frac{2s^2\|\widetilde s_1\|_1}
{\Delta_{\widetilde\rho}}\right\}\right\rceil.
\end{equation}
By \reff{eq:local-coefficient-budget} and $\widetilde\rho\le1$, we have 
\[
\max\left\{1,\frac{2s^2\|\widetilde s_1\|_1}{\Delta_{\widetilde\rho}}\right\}
\le1+\frac{2s^2\|\widetilde s_1\|_1}{\Delta_{\widetilde\rho}}
\le\widetilde\rho^{-1}(1+\Delta_{\widetilde\rho}^{-1}).
\]
Then, we obtain
\begin{equation}\label{eq:cutoff-radius-bound}
 \widetilde N
 \le 1+2\widetilde\rho^{-2}
 \left(\ln(1/\widetilde\rho)
       +\ln(1+\Delta_{\widetilde\rho}^{-1})\right).
\end{equation}
Since $\deg\widetilde\omega=2s\widetilde N$, it follows from
\reff{eq:r_2} and the degree bounds for $\widetilde s_1$ and
$\widetilde\psi_j\widetilde c_j$ that
\begin{equation}\label{eq:transformed-residual-degree}
\begin{aligned}
\deg\widetilde r
&\le\max\left\{\deg\widetilde f,\,
\deg(\widetilde\omega^2\widetilde s_1),\,\deg(\widetilde\psi_j\widetilde c_j)\ (j\in\mathcal E)\right\}\\
&\le\max\{d,\,4s\widetilde N+4s-2+3d,\,2s-1+2d\}=4s(\widetilde N+1)+3d-2.
\end{aligned}
\end{equation}
Thus, we may take $\widetilde D_2=D_1+4s\widetilde N$. This also
bounds the degrees of $(\widetilde\omega\widetilde q_j)^2
\widetilde c_j$ for $j\in\mathcal I$ and
$\widetilde\psi_j\widetilde c_j$ for $j\in\mathcal E$.
By \reff{eq:main-radius-bound},
$\widetilde\rho^{-1}\ge K\ge4\cdot (4+3d)^3$. Hence,
$D_1+4s\le(8+3d)s\le s\widetilde\rho^{-2}$ and
$\ln(1/\widetilde\rho)\ge1$. Substituting
\reff{eq:cutoff-radius-bound} into the expression for
$\widetilde D_2$ gives
\begin{equation}\label{eq:local-data-degrees}
\begin{aligned}
 \widetilde D_2
 &\le D_1+4s+8s\widetilde\rho^{-2}
 \left(\ln(1/\widetilde\rho)
       +\ln(1+\Delta_{\widetilde\rho}^{-1})\right)\\
 &\quad \le 9s\widetilde\rho^{-2}
 \left(\ln(1/\widetilde\rho)
       +\ln(1+\Delta_{\widetilde\rho}^{-1})\right).
\end{aligned}
\end{equation}

We next estimate the coefficient norm of $\widetilde r$.
For $y^{(i)}\in\widetilde X^*\subseteq\bbB^n$, we have
\[
\begin{aligned}
 \left\|1-\frac{\|y-y^{(i)}\|^2}{4}\right\|_1
 &=1-\frac{\|y^{(i)}\|^2}{4}
   +\frac12\sum_{j=1}^n|y_j^{(i)}|+\frac n4\le 1+\frac{\sqrt n}{2}+\frac n4\le n+1,
\end{aligned}
\]
and then
\[
\begin{aligned}
\|\widetilde w_i\|_1
&\le\left\|1-\frac{\|y-y^{(i)}\|^2}{4}\right\|_1^{\widetilde N}
 \le(n+1)^{\widetilde N},\\
\|\widetilde\omega\|_1
&\le\sum_{\varnothing\ne S\subseteq\{1,\ldots,s\}}\prod_{i\in S}\|\widetilde w_i\|_1
 =\prod_{i=1}^s(1+\|\widetilde w_i\|_1)-1\\
&\quad \le\bigl(1+(n+1)^{\widetilde N}\bigr)^s-1
 \le2^s(n+1)^{s\widetilde N}.
\end{aligned}
\]
It follows from \reff{eq:construction-local-bounds} and
\reff{eq:main-radius-bound} that
\[
 \widetilde C(1+\sum_{j\in\mathcal E}\|\widetilde\psi_j\|_1)+\|\widetilde s_1\|_1
 \le\frac{\alpha\beta\theta}{4(4+3d)^3s^3}\,\widetilde\rho^{-1}
 \le\widetilde\rho^{-1}.
\]
Applying these estimates to the residual polynomial in \reff{eq:r_2} gives
\begin{equation}\label{eq:residual-radius-bound}
\begin{aligned}
 \|\widetilde r\|_1
 &\le \|\widetilde f-f_{\min}\|_1
      +\|\widetilde\omega\|_1^2\|\widetilde s_1\|_1
      +\sum_{j\in\mathcal E}
       \|\widetilde\psi_j\|_1\|\widetilde c_j\|_1\\
 &\le 4^s(n+1)^{2s\widetilde N}\left[
   \widetilde C(1+\sum_{j\in\mathcal E}\|\widetilde\psi_j\|_1)
       +\|\widetilde s_1\|_1
      \right]\\
 &\le\widetilde\rho^{-1}4^s(n+1)^{2s\widetilde N}
 \le\widetilde\rho^{-1}(n+1)^{\widetilde D_2/2}.
\end{aligned}
\end{equation}
The last inequality in \reff{eq:residual-radius-bound} follows from
$4^s\le(n+1)^{2s}$ and
$2s(\widetilde N+1)\le\widetilde D_2/2$.

For $2\le j\le n$, the interpolation formula \reff{eq:coordpoly}
and the bound in \reff{bound:Li} give
\[
\begin{aligned}
 \|\widetilde b_j\|_1
 &\le\sum_{i=1}^s|y_j^{(i)}|\|\widetilde L_i\|_1
 \le s(2/\widetilde\zeta)^{s-1},\\
 \|\widetilde b_j'\|_1
 &\le\sum_{i=1}^s|y_j^{(i)}|\|\widetilde L_i'\|_1
 \le(s-1)\sum_{i=1}^s\|\widetilde L_i\|_1
 \le s(s-1)(2/\widetilde\zeta)^{s-1}.
\end{aligned}
\]
Using these bounds and $\|\widetilde L\|_1\le2^s$ in
 \reff{eq:v} and \reff{eq:divdata}, we obtain
\[
\begin{aligned}
 &\widetilde B
 \le1+s(2/\widetilde\zeta)^{s-1},\quad 
 |\widetilde v|_1
 \le2^s+(n-1)\bigl(1+s(2/\widetilde\zeta)^{s-1}\bigr),\\
 &\widetilde C_v
 \le(2/\widetilde\zeta)^{s-1}
 \bigl(1+\sqrt{n-1}\,s(s-1)(2/\widetilde\zeta)^{s-1}\bigr).
\end{aligned}
\]
Since $s\le2^{s-1}$ and $\widetilde\zeta\le 2$, it follows that
\begin{equation}\label{eq:transformed-interpolation-size}
 \max\{\widetilde B,|\widetilde v|_1,\widetilde C_v\}
 \le(4n)^s(2/\widetilde\zeta)^{2s-2}.
\end{equation}
Since
$X^*\subseteq\bbB^n$, we have $\eta_{X^*}\le2$. Thus,
\reff{eq:1sepdata-local} and \reff{eq:main-radius-bound} give
\begin{equation}\label{eq:interpolation-log-bound}
\begin{aligned}
 (4n)^s(2/\widetilde\zeta)^{2s-2}
 &\le (4n)^s
 \left(\frac{2\sqrt{2n}s^2}{\eta_{X^*}}\right)^{2s-2}\le\left(\frac{2s^2\sqrt{2n}}{\eta_{X^*}}\right)^{4s-2}
 \le\widetilde\rho^{-1}.
\end{aligned}
\end{equation}

We now estimate the symmetric polynomial matrix $\widetilde A$
in the representation
$\widetilde r=\widetilde v^{\rm T}\widetilde A\widetilde v$
from Lemma~\ref{lem:divide}. By \reff{eq:divcost} and
\reff{eq:residual-radius-bound}, we have \begin{equation}\label{eq:transformed-division-cost}
\begin{aligned}
 &\deg\widetilde A\le s\widetilde D_2,\\
 &|\widetilde A|_1
 \le\|\widetilde r\|_1(s\widetilde D_2)^{2s}
 \widetilde B^{2\widetilde D_2-2}
 \le\widetilde\rho^{-1}(n+1)^{\widetilde D_2/2}
 (s\widetilde D_2)^{2s}\widetilde B^{2\widetilde D_2-2}.
\end{aligned}
\end{equation}
Since $\eta_{X^*}\le s$, we have
$2s^2\sqrt{2n}/\eta_{X^*}\ge2\sqrt2>e$.
It follows from \reff{eq:main-radius-bound}  that
\[
 \ln(1/\widetilde\rho)
 \ge\ln K+(4s-2)\ln(2\sqrt2)\ge4s.
\]
Moreover, we have $\widetilde B\le\widetilde\rho^{-1}$,
$n+1\le\widetilde\rho^{-1}$, and
$\ln(s\widetilde D_2)\le2\ln\widetilde D_2\le\widetilde D_2$.
Taking logarithms in \reff{eq:transformed-division-cost}
and using these inequalities, we obtain
\[
\begin{aligned}
 \ln|\widetilde A|_1
 &\le\ln(1/\widetilde\rho)
   +\tfrac12\widetilde D_2\ln(n+1)
   +2s\ln(s\widetilde D_2)
   +(2\widetilde D_2-2)\ln\widetilde B\\
 &\le\left(1+\frac{\widetilde D_2}{2}
   +\frac{\widetilde D_2}{2}+2\widetilde D_2-2\right)
   \ln(1/\widetilde\rho)\le3\widetilde D_2\ln(1/\widetilde\rho).
\end{aligned}
\]
It implies that
$|\widetilde A|_1\le\widetilde\rho^{-3\widetilde D_2}$.

Finally, we estimate the degree of $\widetilde H$
and the ratio $|\widetilde H|_1/\widetilde\mu$.
By \reff{eq:Hsize} and \reff{eq:transformed-division-cost},
\begin{equation}\label{eq:transformed-matrix-degree}
 \deg\widetilde H\le\max\{\deg\widetilde A,2s\}
 \le s\widetilde D_2.
\end{equation}
By \reff{eq:multiargs}, we have
\begin{equation}\label{eq:transformed-matrix-parameters}
 \frac1{\widetilde\mu}
 =\frac{16s^2|\widetilde v|_1^2}{\min\{\theta,\Delta_{\widetilde\rho}\}}
 \le\frac{16s^2}{\theta}|\widetilde v|_1^2 (1+\Delta_{\widetilde\rho}^{-1})\le\widetilde\rho^{-3}(1+\Delta_{\widetilde\rho}^{-1}),
\end{equation}
where the last inequality follows from
$16s^2/\theta\le\widetilde\rho^{-1}$ and
$|\widetilde v|_1\le\widetilde\rho^{-1}$.
Substituting $\widetilde\tau_H$ in
\reff{eq:multiargs} into the coefficient norm bound in
\reff{eq:Hsize} and dividing by $\widetilde\mu$, we obtain
\begin{equation}\label{eq:coefficient-norm-product-bound}
\begin{aligned}
 \frac{|\widetilde H|_1}{\widetilde\mu}
 &\le\frac{|\widetilde A|_1}{\widetilde\mu}
 +\frac{4n\widetilde C_v^2s^2|\widetilde v|_1^4
          (\deg\widetilde A)^2|\widetilde A|_1^3}
         {\theta\widetilde\mu^2}\\
 &\le\widetilde\rho^{-3\widetilde D_2-3}
       (1+\Delta_{\widetilde\rho}^{-1})
 +\frac{4ns^4}{\theta}
       \widetilde\rho^{-12-9\widetilde D_2}
       \widetilde D_2^2(1+\Delta_{\widetilde\rho}^{-1})^2\\
 &\le\left(1+\frac{4ns^4}{\theta}\right)
       \widetilde\rho^{-12-9\widetilde D_2}
       \widetilde D_2^2(1+\Delta_{\widetilde\rho}^{-1})^2\\
 &\le\widetilde\rho^{-13-9\widetilde D_2}
       \widetilde D_2^2(1+\Delta_{\widetilde\rho}^{-1})^2.
\end{aligned}
\end{equation}
The second inequality follows from
$\widetilde C_v,|\widetilde v|_1\le\widetilde\rho^{-1}$,
$\deg\widetilde A\le s\widetilde D_2$,
$|\widetilde A|_1\le\widetilde\rho^{-3\widetilde D_2}$,
and the bound on $\widetilde\mu^{-1}$ in
\reff{eq:transformed-matrix-parameters}.
For the third inequality, we use $\widetilde\rho\le1$
and $\widetilde D_2\ge1$.
The last inequality follows from
$1+4ns^4/\theta\le(1+4n)s^4/\theta
\le\widetilde\rho^{-1}$ by \reff{eq:main-radius-bound}.

Taking logarithms in \reff{eq:coefficient-norm-product-bound}
gives
\begin{equation}\label{eq:matrix-log-bound}
\begin{aligned}
 \ln\frac{|\widetilde H|_1}{\widetilde\mu}
 &\le(13+9\widetilde D_2)\ln(1/\widetilde\rho)
      +2\ln\widetilde D_2
      +2\ln(1+\Delta_{\widetilde\rho}^{-1})\\
 &\le(13+10\widetilde D_2)\ln(1/\widetilde\rho)
      +2\ln(1+\Delta_{\widetilde\rho}^{-1})\\
 &\le13\widetilde D_2\ln(1/\widetilde\rho)
      +2\ln(1+\Delta_{\widetilde\rho}^{-1}),
\end{aligned}
\end{equation}
where the second inequality follows from
$2\ln\widetilde D_2\le\widetilde D_2$ and
$\ln(1/\widetilde\rho)\ge1$, and the last inequality
follows from $\widetilde D_2\ge D_1\ge5$.
Substituting \reff{eq:local-data-degrees} into
\reff{eq:matrix-log-bound}, we obtain
\[
\begin{aligned}
 \ln\frac{|\widetilde H|_1}{\widetilde\mu}
 &\le117s\widetilde\rho^{-2}\ln(1/\widetilde\rho)
 \bigl(\ln(1/\widetilde\rho)
       +\ln(1+\Delta_{\widetilde\rho}^{-1})\bigr)
 +2\ln(1+\Delta_{\widetilde\rho}^{-1}).
\end{aligned}
\]
Exponentiating both sides gives
\begin{equation}\label{eq:coefficient-norm-ratio}
 \frac{|\widetilde H|_1}{\widetilde\mu}
 \le (1+\Delta_{\widetilde\rho}^{-1})^2
 \left(\frac{1+\Delta_{\widetilde\rho}^{-1}}
            {\widetilde\rho}\right)^{
        117s\widetilde\rho^{-2}\ln(1/\widetilde\rho)}.
\end{equation}

\section{Proof of the main results}
\label{sec:order-bounds}\label{sec:main-proof}

This section carries out Step~4 of the proof sketch.
We first prove Theorem~\ref{th:struct} by applying the
quantitative matrix Positivstellensatz in
Theorem~\ref{th:matrix-degree} to the matrix representation
constructed in the preceding sections.
We then use the bounds on the number and separation of
minimizers in Appendix~\ref{sec:uniform} to prove
Corollary~\ref{cor:uniform-order}.

\begin{proof}[Proof of Theorem~\ref{th:struct}]

By the constructions in Sections~\ref{sec:proof}
and~\ref{sec:divide}, applied to the transformed
problem \reff{eq:1pop}, we have
\[
\widetilde f-f_{\min}
=\widetilde v^{\rm T}\widetilde H\widetilde v
+\sum_{j\in\mathcal I}
(\widetilde\omega\widetilde q_j)^2\widetilde c_j
+\sum_{j\in\mathcal E}\widetilde\psi_j\widetilde c_j,
\]
where $\widetilde H(y)\succeq\widetilde\mu I_n$
for all $y\in\widetilde X$.
Recall from Section~\ref{sec:quantitative} that
$\widetilde D_2=4s(\widetilde N+1)+3d-2$,
where $\widetilde N$ is defined in
\reff{eq:transformed-cutoff-exponent}.
By \reff{eq:local-data-degrees},
\begin{equation}\label{eq:summary-degree-bound}
\widetilde D_2
\le9s\widetilde\rho^{-2}
\ln\left(
\frac{1+\Delta_{\widetilde\rho}^{-1}}
{\widetilde\rho}\right).
\end{equation}
Moreover, \reff{eq:transformed-matrix-degree}
and \reff{eq:matrix-log-bound} give
\begin{equation}\label{eq:summary-matrix-bounds}
\begin{aligned}
\deg\widetilde H
\le s\widetilde D_2,\quad 
\ln\frac{|\widetilde H|_1}{\widetilde\mu}
\le13\widetilde D_2\ln(1/\widetilde\rho)
+2\ln(1+\Delta_{\widetilde\rho}^{-1}).
\end{aligned}
\end{equation}
In addition, $\deg\widetilde v=s$, and the
terms in the last two sums of the above
representation have degrees at most
$\widetilde D_2$.

Substituting $y=Ux$ and using
$\widetilde f(Ux)=f(x)$ and
$\widetilde c_j(Ux)=c_j(x)$, we obtain
{\small 
\begin{equation}\label{eq:pullback-factorization}
f(x)-f_{\min}
=\widetilde v(Ux)^{\rm T}\widetilde H(Ux)\widetilde v(Ux)+\sum_{j\in\mathcal I}
  \bigl(\widetilde\omega(Ux)\widetilde q_j(Ux)\bigr)^2 c_j(x)
 +\sum_{j\in\mathcal E}\widetilde\psi_j(Ux)c_j(x).
\end{equation}
}
Since $Ux\in\widetilde X$ for every $x\in X$
and $U$ is orthogonal, we have
$\widetilde H(Ux)\succeq\widetilde\mu I_n$
on $X$, and
\[
\deg\bigl(\widetilde H(U\cdot)\bigr)
=\deg\widetilde H\le s\widetilde D_2.
\]
Since $n+\sqrt n\le2n$ and $\widetilde\zeta\le2$,
\reff{eq:interpolation-log-bound} gives
$(n+\sqrt n)^s\le(2n)^s\le\widetilde\rho^{-1}$.
Applying Lemma~\ref{lem:rotBern} and
\reff{eq:summary-matrix-bounds}, we obtain
\begin{equation}\label{eq:local-data-ratio}
\begin{aligned}
 \ln\frac{\|\widetilde H(U\cdot)\|_{\mathrm B}}{\widetilde\mu}
 \le s\widetilde D_2\ln(n+\sqrt n)
+\ln\frac{|\widetilde H|_1}{\widetilde\mu}\le14\widetilde D_2\ln(1/\widetilde\rho)+2\ln(1+\Delta_{\widetilde\rho}^{-1}).
\end{aligned}
\end{equation}

Let
\begin{equation}\label{eq:matrix-certificate-index}
t=\Biggl\lceil
C_0\,8^{7E}(2|\mathcal E|+|\mathcal I|)^3n^2d^6
\kappa^7(s\widetilde D_2)^{14E}
\left(\frac{\|\widetilde H(U\cdot)\|_{\mathrm B}}
{\widetilde\mu}\right)^{7E+3}
\Biggr\rceil.
\end{equation}
By Theorem~\ref{th:matrix-degree}, there exist SOS matrices $S_0,S_j$
$(j\in\mathcal I)$ and symmetric polynomial matrices $S_j$
$(j\in\mathcal E)$ such that
\[
 \widetilde H(Ux)=S_0+\sum_{j\in\mathcal I}c_jS_j+\sum_{j\in\mathcal E}c_jS_j,
\]
where $\deg S_0\le2t$ and $\deg(c_jS_j)\le2t$
for all $j\in\mathcal E\cup\mathcal I$.
Note that $\deg\widetilde v(U\cdot)=s$ and
$\widetilde v(Ux)^{\rm T}S_j(x)\widetilde v(Ux)$
is an SOS polynomial whenever $S_j$ is an SOS matrix. 
It follows that
\[
\widetilde v(Ux)^{\rm T}\widetilde H(Ux)\widetilde v(Ux)
\in\ideal{c_{\mathcal E}}_{2(t+s)}
+\qmod{c_{\mathcal I}}_{2(t+s)}.
\]
Moreover, $X\subseteq\mathcal D$ and
$\widetilde H(Ux)\succeq\widetilde\mu I_n$ on $X$
imply that
\[
\|\widetilde H(U\cdot)\|_{\mathrm B}
\ge\max_{x\in X}\|\widetilde H(Ux)\|_2
\ge\widetilde\mu.
\]
Thus, $\|\widetilde H(U\cdot)\|_{\mathrm B}/
\widetilde\mu\ge1$.
Together with $C_0,E,\kappa\ge1$,
this gives $t\ge\widetilde D_2\ge s$ by
\reff{eq:matrix-certificate-index}.
Combining the above representation with
\reff{eq:pullback-factorization} and the degree bounds
for the remaining terms, we obtain
\[
f-f_{\min}\in
\ideal{c_{\mathcal E}}_{4t}
+\qmod{c_{\mathcal I}}_{4t}.
\]
Consequently, $k_{\rm cert}\le2t$.

We next estimate $t$ in \reff{eq:matrix-certificate-index}.
Since $\widetilde D_2\ge D_1=4s-2+3d\ge4s$ and
$2\ln\widetilde D_2\le\widetilde D_2$, we have
\[
 \ln(s\widetilde D_2)
 =\ln s+\ln\widetilde D_2
 \le s+\tfrac12\widetilde D_2
 \le\widetilde D_2.
\]
Together with $\widetilde D_2\ge5$ and
$\ln(1/\widetilde\rho)\ge4$, this gives
\[
 7\ln8+14\ln(s\widetilde D_2)
 \le20\widetilde D_2
 \le5\widetilde D_2\ln(1/\widetilde\rho).
\]
The quantity inside the ceiling in \reff{eq:matrix-certificate-index}
is at least one, so its ceiling is at most twice its value.
Taking logarithms and using \reff{eq:local-data-ratio} and
$7E+3\le10E$, we obtain
\[
\begin{aligned}
 \ln\frac{t}{2C_0(2|\mathcal E|+|\mathcal I|)^3n^2d^6\kappa^7}
 &\le 7E\ln8+14E\ln(s\widetilde D_2)+(7E+3)\ln\frac{\|\widetilde H(U\cdot)\|_{\mathrm B}}{\widetilde\mu}\\
 &\le145E\widetilde D_2\ln(1/\widetilde\rho)
      +20E\ln(1+\Delta_{\widetilde\rho}^{-1}).
\end{aligned}
\]
Substituting the bound on $\widetilde D_2$ from \reff{eq:local-data-degrees} into the preceding inequality and using
$s\widetilde\rho^{-2}\ln(1/\widetilde\rho)\ge4$, we obtain
\[
\begin{aligned}
 \ln\frac{t}{2C_0(2|\mathcal E|+|\mathcal I|)^3n^2d^6\kappa^7}
 &\le \bigl(1305s\widetilde\rho^{-2}\ln(1/\widetilde\rho)+20\bigr)E
\ln\left(\frac{1+\Delta_{\widetilde\rho}^{-1}}{\widetilde\rho}\right)\\
 &\le1310Es\widetilde\rho^{-2}\ln(1/\widetilde\rho)\ln\left(\frac{1+\Delta_{\widetilde\rho}^{-1}}{\widetilde\rho}\right).
\end{aligned}
\]
Exponentiating and using $k_{\rm cert}\le2t$, we obtain
\[
 k_{\rm cert}\le
 4C_0(2|\mathcal E|+|\mathcal I|)^3n^2d^6\kappa^7
 \left(\frac{1+\Delta_{\widetilde\rho}^{-1}}
 {\widetilde\rho}\right)^{
 1310Es\widetilde\rho^{-2}\ln(1/\widetilde\rho)}.
\]
This proves \reff{eq:main-order-bound}.

\end{proof}

\vspace{.5cm}

\begin{proof}[Proof of Corollary~\ref{cor:uniform-order}]
By Lemma~\ref{lem:minimizer-count} and
\reff{eq:minimizer-separation}, we have
\[
 s\le2^{|\mathcal I|}d^{2n},\qquad
 \eta_{X^*}^{-1}
 \le K_2\left(\frac{C}{\alpha\beta\theta}\right)^{12}.
\]
Consequently,
\[
 \frac{2s^2\sqrt{2n}}{\eta_{X^*}}
 \le 2(2^{|\mathcal I|}d^{2n})^2\sqrt{2n}K_2
 \left(\frac{C}{\alpha\beta\theta}\right)^{12}.
\]
Let $\rho_*$ be as in \reff{eq:uniform-radius-definition}.
By \reff{eq:main-radius-bound} and the preceding estimates,
we have $\rho_*\le\widetilde\rho$. Consequently,
\[
 \rho_*D_1(D_1-1)(D_1-2)\|\widetilde r_1\|_1
 \le\frac{\theta}{4}.
\]
Since $\rho_*^{-1}\ge\widetilde\rho^{-1}$,
the coefficient norm bounds used in
Section~\ref{sec:quantitative} remain valid
with $\rho_*^{-1}$ in place of $\widetilde\rho^{-1}$.
Thus, the constructions and estimates in
Sections~\ref{sec:quantitative} and~\ref{sec:main-proof}
can be repeated with $\rho_*$ and $\Delta_{\rho_*}$
in place of $\widetilde\rho$ and
$\Delta_{\widetilde\rho}$, respectively.
Consequently, using $s\le2^{|\mathcal I|}d^{2n}$, we obtain
\[
k_{\rm cert}
\le 4C_0(2|\mathcal E|+|\mathcal I|)^3n^2d^6\kappa^7
\left(\frac{1+\Delta_{\rho_*}^{-1}}{\rho_*}\right)^{
1310E\,2^{|\mathcal I|}d^{2n}
\rho_*^{-2}\ln(1/\rho_*)}.
\]
This proves \reff{eq:uniform-order-bound}.
\end{proof}

\begin{remark}
The construction of the residual polynomial $r$ is
a key ingredient in our proof. The essential properties
are
\[
\begin{aligned}
r(x^*)&=0,\quad \nabla r(x^*)=0,\quad
\nabla^2r(x^*)\succeq\sigma I_n\quad (\, x^*\in X^*),\\
r(x)&\ge\gamma\dist(x,X^*)^2\quad (\forall\, x\in X),
\end{aligned}
\]
for some $\sigma,\gamma>0$.
As shown in Section~\ref{sec:divide}, these properties
allow us to construct a polynomial representation
$r=v^{\rm T}Hv$, where $H$ is positive definite on $X$.
The optimality conditions in Theorem~\ref{th:struct}
are used to construct such a residual polynomial,
but are not directly needed for the  matrix
representation established in Section~\ref{sec:divide}.
More generally, under the Archimedean assumption,
suppose that a polynomial $r^*$ satisfies the
above properties and admits a decomposition
\[
f-f_{\min}-r^*
=\sum_{j\in\mathcal I}q_j^2c_j
+\sum_{j\in\mathcal E}\psi_jc_j.
\]
If explicit degree and coefficient norm bounds
are available for the polynomials involved, together
with quantitative lower bounds on $\sigma$ and $\gamma$,
the same approach yields an explicit upper bound on
the smallest exact relaxation order.
In particular, the optimality conditions in
Theorem~\ref{th:struct} are not necessary for this
approach. Alternative constructions of $r$ satisfying
these properties may therefore establish quantitative
finite convergence under different assumptions.
\end{remark}

\begin{remark}
We expect that the bound in Theorem~\ref{th:struct}
can be improved in several ways.
First, in the matrix representation
$r=v^{\rm T}Hv$ constructed in
Section~\ref{sec:divide}, the upper bound on the coefficient norm of $H$ may be large relative to the lower bound on its smallest eigenvalue. Alternative constructions
with better degree and coefficient norm estimates
could therefore yield tighter bounds.
Second, the quantitative matrix Positivstellensatz
is another potential source of improvement.
Recent work \cite{Optimal} establishes sharp
degree bounds for Putinar certificates of strictly
positive scalar polynomials. Extending such estimates
to polynomial matrices
could further reduce the bound on $k_{\rm cert}$.
It would be interesting to investigate these
possibilities in future work.
\end{remark}

\vspace{.2cm}

\medskip
\noindent\textbf{Acknowledgement.}
 The author would like to thank Prof. Xiaojun Chen for her generous support and fruitful discussions. The author acknowledges the use of OpenAI's GPT-6 Astra to assist with refining and checking the quantitative
estimates in Section~5. The author takes full
responsibility for the mathematical correctness, content, and conclusions of this paper.

\medskip
\noindent\textbf{Conflict of interest.}
The author declares no competing interests.

\medskip
\noindent\textbf{Data availability.}
 No datasets were generated or analysed in this study.

\appendix
\section{Some basic estimates}\label{app:polynomial-estimates}
This appendix collects some basic results and auxiliary
estimates used in the proofs of the main results.

\begin{lemma}\label{lem:polynomial-estimates}
 Suppose that $q(x)\in\re[x]_d$ and $Q\in\re[x]_d^{m\times m}$. For all $x,y\in\bbB^n$ and  $\alpha\in\N^n$, the following hold:
\bit
\item[(i)]
$|x^\alpha-y^\alpha|\le|\alpha|\,\|x-y\|.$

\item[(ii)]
$\|Q(x)\|_2\le|Q|_1,\quad
\|Q(x)-Q(y)\|_2\le d|Q|_1\|x-y\|.$

\item[(iii)]
$\|\nabla q(x)\|\le d\|q\|_1,\quad
\|\nabla^2q(x)\|_2\le d(d-1)\|q\|_1.$

\item[(iv)]
$\|\nabla^2q(x)-\nabla^2q(y)\|_2
\le d(d-1)(d-2)\|q\|_1\|x-y\|.$
\eit
\end{lemma}
\begin{proof}
(i) For $\alpha_i\ge1$, the identity for a difference of powers gives
\[
 x_i^{\alpha_i}-y_i^{\alpha_i}
 =(x_i-y_i)\sum_{k=0}^{\alpha_i-1}x_i^ky_i^{\alpha_i-1-k}.
\]
Since $x,y\in\bbB^n$, we have $|x_i|\le 1$, $|y_i|\le 1$ for all $i$, and thus 
\[
|x_i^{\alpha_i}-y_i^{\alpha_i}|\le\alpha_i|x_i-y_i|.
\]
This inequality also holds for $\alpha_i=0$. By telescoping the products coordinate by coordinate,
\[
 x^\alpha-y^\alpha=\sum_{i=1}^n (x_i^{\alpha_i}-y_i^{\alpha_i})
   \prod_{j<i}x_j^{\alpha_j}\prod_{j>i}y_j^{\alpha_j}.
\]
 Hence, we obtain
\begin{equation}\label{eq:monomiallip}
\begin{aligned}
 |x^\alpha-y^\alpha|
 &\le\sum_{i=1}^n |x_i^{\alpha_i}-y_i^{\alpha_i}| \le\sum_{i=1}^n\alpha_i|x_i-y_i|\le |\alpha|\,\|x-y\|.
\end{aligned}
\end{equation}
This proves (i).

(ii) Write $Q_{ij}(x)=\sum_{\alpha\in\mathbb N_d^n}(Q_{ij})_\alpha x^\alpha$. Since $|x^\alpha|\le1$ on $\bbB^n$, we have
\[
 |Q_{ij}(x)|
 =\Big|\sum_{\alpha\in\mathbb N_d^n}(Q_{ij})_\alpha x^\alpha\Big|
 \le\sum_{\alpha\in\mathbb N_d^n}|(Q_{ij})_\alpha|
 =\|Q_{ij}\|_1.
\]
Moreover, by \reff{eq:monomiallip},
\begin{align*}
 |Q_{ij}(x)-Q_{ij}(y)|
&  =\Big|\sum_{\alpha\in\mathbb N_d^n}(Q_{ij})_\alpha(x^\alpha-y^\alpha)\Big|\le\sum_{\alpha\in\mathbb N_d^n}|(Q_{ij})_\alpha|\,|x^\alpha-y^\alpha|\\
 &\qquad \le\sum_{\alpha\in\mathbb N_d^n}|(Q_{ij})_\alpha|\,|\alpha|\,\|x-y\|\le d\|x-y\|\,\|Q_{ij}\|_1.
\end{align*}
Since the spectral norm of a matrix is bounded by the sum of the absolute values of its entries, we have
\begin{align*}
 \|Q(x)\|_2
 &\le\sum_{i,j=1}^m|Q_{ij}(x)|
 \le|Q|_1,\\
 \|Q(x)-Q(y)\|_2
 &\le\sum_{i,j=1}^m|Q_{ij}(x)-Q_{ij}(y)|\le d\|x-y\||Q|_1.
\end{align*}
This proves (ii).

(iii) For any $\alpha\in\N^n$, we have
\[
\|\partial_i x^\alpha\|_1=\alpha_i,\qquad
\|\partial_{ij}x^\alpha\|_1=
\begin{cases}
\alpha_i(\alpha_i-1), & i=j,\\
\alpha_i\alpha_j, & i\ne j.
\end{cases}
\]
Hence,
\[
 \sum_{i=1}^n\|\partial_i x^\alpha\|_1=|\alpha|,
 \qquad
 |\nabla^2x^\alpha|_1
 =\sum_{i=1}^n\alpha_i(\alpha_i-1)
 +\sum_{i\ne j}\alpha_i\alpha_j
 =|\alpha|(|\alpha|-1).
\]
Write $q=\sum_{\alpha\in\mathbb N_d^n}q_\alpha x^\alpha$. Then,
we have
\begin{align*}
 \sum_{i=1}^n\|\partial_i q\|_1
 &=\sum_{i=1}^n
   \|\sum_{\alpha\in\mathbb N_d^n}q_\alpha\partial_i x^\alpha\|_1 \le\sum_{i=1}^n\sum_{\alpha\in\mathbb N_d^n}
|q_\alpha|\,\|\partial_i x^\alpha\|_1\\
 &\quad =\sum_{\alpha\in\mathbb N_d^n}|q_\alpha|
\sum_{i=1}^n\|\partial_i x^\alpha\|_1=\sum_{\alpha\in\mathbb N_d^n}|q_\alpha|\,|\alpha|\le d\sum_{\alpha\in\mathbb N_d^n}|q_\alpha|
 =d\|q\|_1.
\end{align*}
Similarly, for the second order partial derivatives,
\begin{align*}
 |\nabla^2q|_1
 &= |\sum_{\alpha\in\mathbb N_d^n}q_\alpha\nabla^2 x^\alpha|_1\le\sum_{\alpha\in\mathbb N_d^n}
 |q_\alpha|\,|\nabla^2x^\alpha|_1\\
 &\quad =\sum_{\alpha\in\mathbb N_d^n}
 |q_\alpha|\,|\alpha|(|\alpha|-1)
 \le d(d-1)\|q\|_1.
\end{align*}
Since $|p(x)|\le\|p\|_1$ for any $p\in\mR[x]$
and $x\in\bbB^n$, we have
\be\label{eq:derivativebounds}
\begin{aligned}
 \|\nabla q(x)\|
 &\le\sum_{i=1}^n|\partial_iq(x)|
 \le\sum_{i=1}^n\|\partial_iq\|_1
 \le d\|q\|_1,\\
 \|\nabla^2q(x)\|_2
 &\le|\nabla^2q|_1
 \le d(d-1)\|q\|_1.
\end{aligned}
\ee
This proves (iii).

(iv) For $d\le 2$, the Hessian matrix $\nabla^2q(x)$ is  constant, so both sides of the desired inequality vanish. Suppose now that $d>2$.
Since $\deg(\nabla^2q)\le d-2$, by (ii) and the
coefficient norm estimate in \reff{eq:derivativebounds},
we have
\be\label{eq:hesslip}
\begin{aligned}
 \|\nabla^2q(x)-\nabla^2q(y)\|_2
 &\le(d-2)|\nabla^2q|_1\|x-y\|\\
 &\le d(d-1)(d-2)\|q\|_1\|x-y\|,
\end{aligned}
\ee
which proves (iv). 
\end{proof}

\begin{lemma}\label{lem:separating}
Let $x^{(1)},\ldots,x^{(s)}\in\mR^n$ be pairwise distinct
points, with $s\ge2$. Then there exists an orthogonal
matrix $U\in\mR^{n\times n}$ such that
\be\label{eq:projectedsep}
 \min_{i<j}|(Ux^{(i)})_1-(Ux^{(j)})_1|
 \ge
 \frac{\min_{i<j}\|x^{(i)}-x^{(j)}\|}
 {s^2\sqrt{2n}}.
\ee
In particular, the first coordinates of $Ux^{(1)},\ldots,Ux^{(s)}$ are pairwise distinct.
\end{lemma}

\begin{proof}
For $i<j$, set
\[
 w_{ij}:=
 \frac{x^{(i)}-x^{(j)}}
 {\|x^{(i)}-x^{(j)}\|}.
\]
Let $\xi$ be an $n$-dimensional standard Gaussian random vector. Since $\|w_{ij}\|=1$,
each $\xi^{\rm T}w_{ij}$ is a standard normal random variable, and hence
\[
 \mathbb P\bigl(|\xi^{\rm T}w_{ij}|<s^{-2}\bigr)
 \le \frac{1}{\sqrt{2\pi}}\cdot 2s^{-2}\le  \sqrt{\frac2\pi}\,s^{-2}.
\]
By the union bound, we have
\[
 \mathbb P\bigl(
 \exists\,i<j:\ |\xi^{\rm T}w_{ij}|<s^{-2}
 \bigr)
 \le
 \binom{s}{2}\sqrt{\frac2\pi}\,s^{-2}
 <\sqrt{\frac{1}{2\pi}}.
\]
Moreover, since $\mathbb E\|\xi\|^2=n$, Markov's
inequality gives
\[
 \mathbb P\bigl(\|\xi \|\ge\sqrt{2n}\bigr)
 \le\frac12.
\]
Since $\sqrt{\frac{1}{2\pi}}+\frac12<1$,
there exists a nonzero $\bar{\xi}\in\mR^n$ satisfying
\[
 |\bar{\xi}^{\rm T}w_{ij}|\ge s^{-2}
 \quad\text{for all }i<j,
 \qquad
 \|\bar{\xi}\|<\sqrt{2n}.
\]
Set $u=\bar{\xi}/\|\bar{\xi}\|$ and choose an orthogonal
matrix $U$ whose first row is $u^{\rm T}$.
For all $i<j$, we have
{\small 
\[
 |(Ux^{(i)})_1-(Ux^{(j)})_1|=|u^{\rm T}(x^{(i)}-x^{(j)})|
 =\frac{\|x^{(i)}-x^{(j)}\|
 |\bar{\xi}^{\rm T}w_{ij}|}{\|\bar{\xi}\|}
 \ge
 \frac{\min_{i<j}\|x^{(i)}-x^{(j)}\|}
 {s^2\sqrt{2n}}.
\]
}
Taking the minimum over $i<j$ proves
\reff{eq:projectedsep}.
\end{proof}

\begin{lemma}
\label{rem:rotation}
Let $q\in\mR[x]_d$ and let $U\in\mR^{n\times n}$ be
an orthogonal matrix. Set $\widetilde q(y):=q(U^{\rm T}y)$.
Then
\be\label{eq:rotationnorm}
 \|\widetilde q\|_1\le n^{d/2}\|q\|_1.
\ee
\end{lemma}

\begin{proof}
Since $U$ is orthogonal, the Cauchy--Schwarz inequality
gives
\[
 \left\|(U^{\rm T}y)_i\right\|_1
 =\sum_{j=1}^n|U_{ji}|
 \le\sqrt n\left(\sum_{j=1}^n U_{ji}^2\right)^{1/2}
 =\sqrt n,\qquad i=1,\ldots,n.
\]
Write $q(x)=\sum_{\alpha\in\mathbb N_d^n}q_\alpha x^\alpha$.
By the submultiplicativity of the coefficient $\ell_1$-norm,
we obtain
\[
 \|\widetilde q\|_1
 \le\sum_{\alpha\in\mathbb N_d^n}|q_\alpha|
 \prod_{i=1}^n\left\|(U^{\rm T}y)_i\right\|_1^{\alpha_i}\le\sum_{\alpha\in\mathbb N_d^n}|q_\alpha|n^{|\alpha|/2}
 \le n^{d/2}\|q\|_1.
\]

\end{proof}

\begin{lemma}\label{lem:rotBern}
Let $F\in \re[x]^{m\times m}$ be a symmetric polynomial matrix of degree $d$,
and let $U\in\mR^{n\times n}$ be an orthogonal matrix.
Then
\be\label{eq:rotBern}
 \|F(U\cdot)\|_{\mathrm B}
 \le(n+\sqrt n)^d|F|_1.
\ee
\end{lemma}

\begin{proof}
	
Write $F(y)=\sum_{\beta\in\mathbb N_d^n}F_\beta y^\beta$,
where $F_\beta\in\mR^{m\times m}$ are symmetric. Then
\[
 F(Ux)=\sum_{\beta\in\mathbb N_d^n}F_\beta(Ux)^\beta
 =\sum_{\beta\in\mathbb N_d^n}F_\beta
 \prod_{i=1}^n(Ux)_i^{\beta_i}.
\]
The vertices of $\mathcal D$ are $(-1,\ldots,-1)$
and the $n$ points obtained by replacing one coordinate
by $n+\sqrt n-1$.
The Euclidean norm of each vertex is at most $n+\sqrt n$,
since
\[
 (n+\sqrt n-1)^2+n-1\le(n+\sqrt n)^2.
\]
Since $U$ is orthogonal and the degree-one Bernstein
coefficients of an affine polynomial are its values at
the vertices of the simplex
\cite[Proposition~2.7(i)]{LeroyR}, we have
$\|(U\cdot)_i\|_{\mathrm B,1}
 \le n+\sqrt n$ for $i=1,\dots,n.$
By the degree elevation property 
and the product inequality for Bernstein norms \cite{Farin}, we have
\[
 \|(U\cdot)^\alpha\|_{\mathrm B,d}
 \le\|(U\cdot)^\alpha\|_{\mathrm B,|\alpha|}
 \le\prod_{i=1}^n\|(U\cdot)_i\|_{\mathrm B,1}^{\alpha_i}
 \le(n+\sqrt n)^{|\alpha|},
\]
for every $\alpha\in\mathbb N_d^n$.
Since $U$ is invertible, we have $\deg F(U\cdot)=d$.
For each $\beta\in\mathbb N_d^n$, write
\[
 (Ux)^\beta
 =\sum_{\alpha\in\mathbb N_d^n}
 b_{\beta,\alpha}B_\alpha^{(d)}(x).
\]
Substituting these Bernstein expansions into $F(Ux)$,
we obtain
\[
F(Ux)
=\sum_{\beta\in\mathbb N_{d}^n}
F_\beta \sum_{\alpha\in\mathbb N_{d}^n}
b_{\beta,\alpha}B_\alpha^{(d)}(x)=\sum_{\alpha\in\mathbb N_d^n}
 (\sum_{\beta\in\mathbb N_d^n}
 b_{\beta,\alpha}F_\beta)B_\alpha^{(d)}(x).
\]
Note that
\[
 \sum_{\beta\in\mathbb N_d^n}\|F_\beta\|_2
 \le\sum_{\beta\in\mathbb N_d^n}
 \sum_{j,k=1}^m|(F_\beta)_{jk}|
 =|F|_1.
\]
Consequently,
\begin{align*}
 \|F(U\cdot)\|_{\mathrm B}
 &=\max_{\alpha\in\mathbb N_d^n}
 \|\sum_{\beta\in\mathbb N_d^n}
 b_{\beta,\alpha}F_\beta\| _2\le\sum_{\beta\in\mathbb N_d^n}
 \|F_\beta\|_2
 \max_{\alpha\in\mathbb N_d^n}|b_{\beta,\alpha}|\\
 &=\sum_{\beta\in\mathbb N_d^n}
 \|F_\beta\|_2\|(U\cdot)^\beta\|_{\mathrm B,d}\le(n+\sqrt n)^d
 \sum_{\beta\in\mathbb N_d^n}\|F_\beta\|_2\le(n+\sqrt n)^d|F|_1.
\end{align*}

\end{proof}

\begin{lemma}\label{lem:linear-division}
Suppose that $h(t)=\sum_{i=0}^{d}h_it^i\in\re[t]$
is divisible by $t-a$, where $a\in\re$ and $|a|\le1$.
Then
\[
 \left\|\frac{h}{t-a}\right\|_1\le d\|h\|_1.
\]
\end{lemma}

\begin{proof}
Since $t-a$ divides $h$, we have $h(a)=0$. Thus,
\[
\begin{aligned}
 \frac{h(t)}{t-a}
 =\frac{h(t)-h(a)}{t-a}
 =\sum_{i=1}^{d}h_i\frac{t^i-a^i}{t-a}&=\sum_{i=1}^{d}h_i\sum_{j=0}^{i-1}a^{i-1-j}t^j\\
 &=\sum_{j=0}^{d-1}
 \Bigl(\sum_{i=j+1}^{d}h_ia^{i-1-j}\Bigr)t^j.
\end{aligned}
\]
Since  $|a|\le1$, we obtain
\[
\begin{aligned}
 \left\|\frac{h}{t-a}\right\|_1
 \le\sum_{k=0}^{d-1}
       \sum_{j=k+1}^{d}|h_j|=\sum_{j=1}^{d}j|h_j|
 \le d\|h\|_1.
\end{aligned}
\]
\end{proof}

\begin{lemma}\label{lem:polynomial-composition}
Let $p\in\re[x]_d$ and let
$\Psi=(\psi_1,\ldots,\psi_n)^{\rm T}\in \re[x]^n$ be nonzero.
Suppose that $\|\psi_i\|_1\le M$ for $i=1,\ldots,n$ and some constant $M\ge1$. Then
\[
 \deg(p\circ\Psi)\le d\deg\Psi,\quad
 \|p\circ\Psi\|_1\le M^d\|p\|_1.
\]
\end{lemma}

\begin{proof}
Write $p(x)=\sum_{\alpha\in\mathbb N_d^n}p_\alpha x^\alpha$ and
$\Psi(x)^\alpha=\prod_{i=1}^n\psi_i(x)^{\alpha_i}$.
For each $\alpha\in\mathbb N_d^n$, we have
\[
 \deg\bigl(\Psi^\alpha\bigr)\le   \sum_{i=1}^n \alpha_i\deg\psi_i \le|\alpha|\deg\Psi\le d\deg\Psi.
\]
Since $p\circ\Psi=\sum_{\alpha\in\mathbb N_d^n}
p_\alpha\Psi^\alpha$, it follows that $\deg(p\circ\Psi)\le d\deg\Psi$.
By the submultiplicativity of the coefficient norm
and $M\ge1$, we have
\[
 \|\Psi^\alpha\|_1
 \le\prod_{i=1}^n\|\psi_i\|_1^{\alpha_i}
 \le M^{|\alpha|}\le M^d.
\]
The triangle inequality now gives
\[
\begin{aligned}
 \|p\circ\Psi\|_1
 &=\|\sum_{\alpha\in\mathbb N_d^n}p_\alpha\Psi^\alpha\|_1\le\sum_{\alpha\in\mathbb N_d^n}|p_\alpha|\,\|\Psi^\alpha\|_1
 \le M^d\sum_{\alpha\in\mathbb N_d^n}|p_\alpha|
 =M^d\|p\|_1.
\end{aligned}
\]
\end{proof}

\section{Bounds on the number and separation of minimizers}\label{sec:uniform}
In this appendix, we derive an upper bound on the
number $s$ of minimizers and a lower bound on their
minimum pairwise distance $\eta_{X^*}$ in terms of
the other quantitative parameters in \reff{eq:inputs}.
These bounds are used to prove
Corollary~\ref{cor:uniform-order}.

\begin{lemma}\label{lem:minimizer-count}
Suppose that the LICQ, SC and SOSC hold at every minimizer of \reff{eq:pop}. Then the number of minimizers satisfies 
\[
 s\le 2^{|\mathcal I|}d^{2n}.
\]
\end{lemma}

\begin{proof}
	Let $x^*$ be a minimizer of \reff{eq:pop} with active set
	$J:=J(x^*)$. Since the LICQ holds at $x^*$, we have $|J|\le n$,
and there exists a unique KKT multiplier vector
$\lambda(x^*)$ associated with $x^*$. Consider the KKT equations in $(x,\lambda_J)$, where
$\lambda_J:=(\lambda_j)_{j\in J}$:
	\[
	\nabla f(x)-\sum_{j\in J}\lambda_j\nabla c_j(x)=0,
	\qquad c_j(x)=0\quad(j\in J).
	\]
Set $\mathscr L_J(x,\lambda_J)
=f(x)-\sum_{j\in J}\lambda_jc_j(x)$. The Jacobian of the above KKT equations with respect to
$(x,\lambda_J)$ is
	\[
	\begin{bmatrix}
		\nabla_{xx}^2\mathscr L_J(x,\lambda_J)&-\nabla c_J(x)\\
		\nabla c_J(x)^{\rm T}&0
	\end{bmatrix}.
	\]
Let $(u,w)\in\mR^n\times\mR^{|J|}$ be in the kernel
of this Jacobian at $(x^*,\lambda_j(x^*)~(j\in J))$. Then
\[
\begin{aligned}
 \nabla_{xx}^2\mathscr L_J(x^*,\lambda_J(x^*))u
 -\nabla c_J(x^*)w&=0,\\
 \nabla c_J(x^*)^{\rm T}u&=0.
\end{aligned}
\]
By the second equation, $u\in T_{x^*}$.
Multiplying the first equation on the left by
$u^{\rm T}$ yields
\[
 u^{\rm T}\nabla_{xx}^2\mathscr L_J(x^*,\lambda_J(x^*))u
 =\big(\nabla c_J(x^*)^{\rm T}u\big)^{\rm T}w=0.
\]
By the SOSC, we have $u=0$.
Substituting this into the first equation gives
$\nabla c_J(x^*)w=0$, and hence $w=0$ by the LICQ.
Thus, the Jacobian is nonsingular at
$(x^*,\lambda_J(x^*))$.

Consequently, for every minimizer with active index
set $J$, the associated KKT pair is an isolated complex
solution of the above KKT equations.
Since there are $n+|J|$ equations in $n+|J|$ variables,
each of total degree at most $d$,
the B\'ezout bound for isolated complex solutions
\cite[Theorem~2.1]{Sottile} implies that the number of
such KKT pairs is at most $d^{n+|J|}\le d^{2n}$.
Since every active index set contains $\mathcal E$,
there are at most $2^{|\mathcal I|}$ possible active
index sets. Summing over all such sets proves the result.

\end{proof}

\begin{lemma}\label{th:minimizer-separation}
Suppose that the LICQ,  
SC, and SOSC hold at every minimizer of \reff{eq:pop}. Then the minimum pairwise
distance satisfies
\begin{equation}\label{eq:minimizer-separation}
\eta_{X^*}\ge
K_2^{-1}\left(\frac{\alpha\beta\theta}{C}\right)^{12},
\end{equation}
where  $K_1=d^2(1+nd)$, and
\begin{equation}\label{eq:K2-definition}
K_2=\max\Bigl\{K_1,\,
12d(3d-1)(3d-2)
\bigl[1+|\mathcal I|d(1+K_1^2)^2
+|\mathcal E|(d+2K_1^2)\bigr]\Bigr\}.
\end{equation}
\end{lemma}

\begin{proof}
Fix a minimizer $x^*\in X^*$ and let $r_0$ be the
residual polynomial defined in \reff{eq:r0},
with the uniform parameters $\alpha,\beta,\theta$
given in \reff{def:alphabeta} and with $M$ and $\tau$
chosen as in \reff{eq:lmdata}. Then $\deg r_0\le3d$, and
\[
\begin{aligned}
\|r_0\|_1
&\le C+
\sum_{j\in I_{x^*}}|\lambda_j(x^*)|
(1+\tau\|c_j\|_1)^2\|c_j\|_1+
\sum_{j\in\mathcal E}
\bigl(|\lambda_j(x^*)|+2\tau\|c_j\|_1\bigr)
\|c_j\|_1\\
&\le C+
|\mathcal I|\frac{dC^2}{\alpha}(1+\tau C)^2
+|\mathcal E|C^2
\left(\frac d\alpha+2\tau\right),
\end{aligned}
\]
where the last inequality follows from \reff{bound:lambda}
and $\|c_j\|_1\le C$.
Since $C\ge1$ and $0<\alpha,\beta,\theta\le1$,
it follows from \reff{eq:local-data-multipliers} that
\[
\begin{aligned}
1+\tau C
&\le1+K_1^2\frac{C^5}{\alpha^4\beta\theta}
\le(1+K_1^2)\frac{C^5}{\alpha^4\beta\theta},\\
\frac d\alpha+2\tau
&\le\frac d\alpha+
2K_1^2\frac{C^4}{\alpha^4\beta\theta}
\le(d+2K_1^2)\frac{C^4}{\alpha^4\beta\theta}.
\end{aligned}
\]
Substituting these estimates into the bound on
$\|r_0\|_1$ yields
\[
\begin{aligned}
\frac{\|r_0\|_1}{\theta}
&\le\frac C\theta+
|\mathcal I|d(1+K_1^2)^2
\frac{C^{12}}{\alpha^9\beta^2\theta^3}+
|\mathcal E|(d+2K_1^2)
\frac{C^6}{\alpha^4\beta\theta^2}.
\end{aligned}
\]
Set $\rho_0=K_2^{-1}
\left(\frac{\alpha\beta\theta}{C}\right)^{12}$.
Since
\[
\frac C\theta
\le\frac{C^6}{\alpha^4\beta\theta^2}
\le\frac{C^{12}}{\alpha^9\beta^2\theta^3},
\]
it follows from the definition of $K_2$ that
\[
12\rho_0d(3d-1)(3d-2)
\frac{\|r_0\|_1}{\theta}
\le\rho_0K_2
\frac{C^{12}}{\alpha^9\beta^2\theta^3}=\alpha^3\beta^{10}\theta^9\le1.
\]
Hence, $\rho_0$ satisfies \reff{eq:rho} at $x^*$ for $D_0=3d$.
By the construction of $r_0$ in \reff{eq:r0},
we have $f-f_{\min}\ge r_0$ on $X$.
Thus, it follows from Lemma~\ref{lem:hess} that 
\[
f(x)-f_{\min}\ge r_0(x)
\ge\frac{\theta}{8}\|x-x^*\|^2
\]
for every $x\in X$ with $\|x-x^*\|\le\rho_0$.
Consequently, no distinct minimizer lies within
distance $\rho_0$ of $x^*$.
Since $x^*$ is arbitrary, we have
$\eta_{X^*}>\rho_0$ when $s\ge2$.
When $s=1$, we also have $\eta_{X^*}=1\ge\rho_0$,
since $K_2\ge1$ and $\alpha\beta\theta\le C$.
This proves \reff{eq:minimizer-separation}.
\end{proof}

\end{document}